\documentclass[a4paper]{amsart}
\usepackage{fullpage}
\usepackage{placeins}
\usepackage{amsmath,amssymb,tikz}
\usetikzlibrary{arrows.meta}
\definecolor{curveink}{RGB}{34,60,87}
\definecolor{curveblue}{RGB}{0,104,121}
\definecolor{curveochre}{RGB}{157,78,25}
\tikzset{proof diagram/.style={
  font=\small,color=curveink,
  >={Stealth[length=4.2pt,width=3.5pt]},
  line cap=round,line join=round}}
\usepackage[T1]{fontenc}
\usepackage{lmodern}
\usepackage{microtype}
\usepackage[hypertexnames=false]{hyperref}
\usepackage{doi}

\hypersetup{colorlinks=true,linkcolor=blue,citecolor=blue,urlcolor=blue,
pdftitle={A quantitative full degree theorem and a proof of the Krzy\.z conjecture}}
\newtheorem{thm}{Theorem}[section]
\numberwithin{equation}{section}
\newtheorem{lem}[thm]{Lemma}
\newtheorem{conj}[thm]{Conjecture}
\newtheorem{rem}[thm]{Remark}
\newcommand{\D}{\mathbb D}
\newcommand{\T}{\mathbb T}
\newcommand{\R}{\mathbb R}
\newcommand{\Z}{\mathbb Z}
\newcommand{\dd}{\,d}
\newcommand{\arx}[1]{\href{https://arxiv.org/abs/#1}{arXiv:#1}}
\newcommand{\kr}{Krzy\.z}
\allowdisplaybreaks[1]

\title[Proof of the Krzy\.z conjecture]%
{A quantitative full degree theorem
and a proof of the Krzy\.z conjecture}
\author[T.~Zhang]{Teng Zhang}

\address{School of Mathematics and Statistics, Xi'an Jiaotong University, Xi'an 710049, P. R. China}
\email{teng.zhang@stu.xjtu.edu.cn}
\date{December 11, 2026}

\begin{document}

\begin{abstract}
In 2021, Agler and McCarthy proposed a remarkable two-step
program for proving the celebrated \kr\ conjecture. The first step,
an entropy inequality for polynomials with all their zeros
on the unit circle, was  established by Lei and the
author. We complete the program by establishing a quantitative
full degree theorem. More precisely, if
$f(z)=\sum_{k=0}^{\infty}a_kz^k$ is a singular inner function
whose singular measure is supported on $m<n$ points, then
\[
 |a_n|\le\frac{2}{e}-\frac{1}{15}\left(1-\frac{m}{n}\right).
\]
As a consequence, we prove the \kr\ conjecture in full
generality and characterize all cases of equality. A Lean 4 formalization of the main results is also provided.
\end{abstract}
\maketitle

\section{Introduction}

\subsection{The \kr\ conjecture}
Let $H(\D)$ denote the class of holomorphic functions on the open unit disk
$\D=\{z\in\mathbb C:|z|<1\}$, and put
\[
 \Omega=\{f\in H(\D):f(\D)\subset\D\setminus\{0\}\}.
\]
For $f\in\Omega$, write its Taylor expansion as
\[
 f(z)=\sum_{n=0}^{\infty}a_nz^n.
\]

At the Fourth Conference on Analytic Functions held in \L\'od\'z
in 1966, Krzy\.z~\cite{Krz68} posed the following conjecture.
Like the Bieberbach conjecture~\cite{Bie16}, proved by
de Branges~\cite{dB85} in 1984, it concerns sharp bounds for
Taylor coefficients and has since become one of the central
problems in geometric function theory.

\begin{conj}[\kr]\label{krzyz}
Let $f\in\Omega$. Then for every integer $n\ge1$,
\[
 |a_n|\le\frac{2}{e}.
\]
Moreover, equality holds for a given $n$ if and only if
$f(z)=\alpha\exp\!\left(\frac{\zeta z^n-1}{\zeta z^n+1}\right)$
for some $\alpha,\zeta\in\mathbb C$ with $|\alpha|=|\zeta|=1$.
\end{conj}

Table~\ref{tab:progress} lists the sharp bounds for $1\le n\le7$
and several upper bounds valid for all $n\ge1$.

\begin{table}[htbp]
\centering
\begingroup
\small
\setlength{\tabcolsep}{5pt}
\renewcommand{\arraystretch}{1.3}
\begin{tabular}{|c|l|c|}
\hline
Upper bound & Hypotheses & Reference \\
\hline
$2/e$ & $n=1$ &
    Levin, Fenchel, and Reissner~\cite{LFR34} \\
$2/e$ & $n=2$ & Krzy\.z \cite{Krz68}, Reade, and MacGregor (unpublished) \\
$2/e$ & $n=3$ & Hummel--Scheinberg--Zalcman~\cite{HSZ77} \\
$2/e$ & $n=4$ & Tan~\cite{Tan83}, Brown~\cite{Bro87} \\
$2/e$ & $n=5$ & Samaris~\cite{Sam03} \\
$2/e$ & $n=6$ & Wikstr\"om~\cite{Wik26} \\
$2/e$ & $n=7$ & Xie~\cite{Xie26}, Wikstr\"om~\cite{Wik26} \\
\hline
$\displaystyle 1-\frac{1}{3\pi}+\frac{4}{\pi}\sin\frac{1}{12}$
 & $n\ge1$ & Horowitz~\cite{Hor78} \\
$\displaystyle \frac{4}{5}+\frac{4}{\pi}\sin\frac{\pi}{20}$
 & $n\ge1$ & Ermers~\cite{Erm90} \\
$0.85084$ & $n\ge1$ & Tanaka~\cite{Tan26} \\
\hline
\end{tabular}\par
\endgroup
\smallskip
\caption{Progress on Conjecture~\ref{krzyz}.}
\label{tab:progress}
\end{table}

The case $n=1$ was also considered by Shapiro and
Robertson~\cite{SR53}. For the early history of the conjecture,
we refer to Mart\'in, Sawyer, Uriarte-Tuero, and
Vukoti\'c~\cite{MSUV15}. A detailed account of the \kr\
conjecture can be found in the monograph of Peretz~\cite{Per21}.
The survey by B\'en\'eteau and Khavinson~\cite{BK07} places
the conjecture in the broader context of extremal problems
for nonvanishing analytic functions.

Various estimates for the higher coefficients have been
obtained in \cite{PS81,Kor93,Stu26}. Koepf and
Schmersau~\cite{KS94} explored the connection with Bateman
functions, while Stupin~\cite{Stu25a} studied the relation
between the \kr\ conjecture and convex univalent functions.
Extensions of the conjecture to Hardy spaces have also
received considerable attention~\cite{Bro85,BW88,Suf90,BK04}.
For other closely related coefficient problems, we refer
to \cite{LS96,LS98,Sam01,GMS03,ILV26}.

Of particular relevance to the present paper is the study
of the structure of extremal functions
\cite{Per91,Per92,Sza94,Stu25b,ELMSUV26}. For a general
treatment of extremal problems in complex analysis, see
Khavinson~\cite{Kha86}. Other aspects of the conjecture
have been investigated in connection with polynomial
inequalities~\cite{Per93,Per02}, local extremal problems
and related coefficient functionals~\cite{Rom03,SS05,PR06}.
More recently, Efraimidis et al.~\cite{ELMUV26} studied
the boundary behavior of atomic singular inner functions.

Let $\T=\partial\D$. For each integer $m\ge1$, define
\[
 \mathcal R_m=\left\{
 ia+\sum_{\ell=1}^{m}w_\ell\frac{\tau_\ell+z}{\tau_\ell-z}
 \ \middle|\ a\in\R,\quad w_\ell>0,\quad
 \tau_\ell\in\T\ \text{distinct}\right\}.
\]
The real part of a function in $\mathcal R_m$ is the Poisson
integral of $\sum_{\ell=1}^m w_\ell\delta_{\tau_\ell}$.
Uniqueness of the representing measure
\cite[Corollary~6.15]{ABR01} makes the number $m$
independent of the representation. For $f\in\Omega$ a change
of branch of $-\log f$ affects only the imaginary constant.

The following fundamental theorem of Hummel, Scheinberg, and
Zalcman~\cite{HSZ77} reduces Conjecture~\ref{krzyz} to a
finite-dimensional extremal problem. A short proof based on
Pick's interpolation theorem~(see ~\cite[Chapter~I]{Gar07}) was later given by Agler and
McCarthy~\cite{AM21}. 

\begin{thm}[\cite{HSZ77}]\label{HSZ}
Let $n\ge1$ and suppose that $f\in\Omega$ maximizes $|a_n|$
over $\Omega$. Then $-\log f\in\mathcal R_m$ for some
$1\le m\le n$.
\end{thm}

Agler and McCarthy~\cite{AM21} established a remarkable
connection between Conjecture~\ref{krzyz} and an entropy
inequality for polynomials with all their zeros on $\T$.
The latter was recently proved by Lei and the author~\cite{LZ26}.
For another proof by the author, see~\cite{Zha26a}.

By the reduction of Agler and McCarthy, the entropy inequality
implies Conjecture~\ref{krzyz} whenever every extremal function
has exactly $n$ atoms. Conversely, each function in the equality
statement of Conjecture~\ref{krzyz} has $n$ equally spaced atoms,
each of mass $1/n$. We thus obtain the following characterization.

\begin{thm}[\cite{AM21,LZ26}]\label{full-degree}
Let $n\ge1$. Conjecture~\ref{krzyz} holds for the $n$th coefficient
if and only if every $f\in\Omega$ maximizing $|a_n|$ over $\Omega$
satisfies $-\log f\in\mathcal R_n$.
\end{thm}

MacDonald~\cite{Mac26a} proved that every
extremal function has at least $cn$ atoms for an absolute
constant $c>0$. He~\cite{Mac26b} also proved that $|f(0)|\le 1/e$ for
every extremal function.

In this paper, we establish a quantitative full degree theorem
that yields a proof of Conjecture~\ref{krzyz}. More precisely,
we obtain the following bound for $|a_n|$ in terms of the
number of atoms in the representing measure of $-\log f$.

\begin{thm}\label{main}
Let $1\le m<n$ and suppose that $f\in\Omega$ satisfies
$-\log f\in\mathcal R_m$. Then
\[
 |a_n|\le\frac{2}{e}-\frac{1}{15}\left(1-\frac{m}{n}\right).
\]
\end{thm}

\begin{rem}
Let $c_*$ denote the best possible constant in Theorem~\ref{main},
that is,
\[
 c_*=\inf_{\substack{1\le m<n\\
 f\in\Omega,\,-\log f\in\mathcal R_m}}
 \frac{n}{n-m}\left(\frac{2}{e}-|a_n|\right).
\]
The constant $1/15$ is not sharp. In fact, the proof of
Theorem~\ref{main} yields
$c_*\ge(\sin 1-5/8)/\pi>1/15$.
Numerical experiments suggest that
\[
 c_*\approx 0.2065933944.
\]
It appears that the optimal constant is approached as
$n\to\infty$ with $m=n-1$. Determining its exact value remains
an open problem, and it is unclear whether $c_*$ admits a
closed-form expression.
\end{rem}

\begin{thm}\label{asymptotic}
Let $(m_n)_{n\ge2}$ be a sequence of positive integers with
$m_n<n$. There exists a sequence $(f_n)_{n\ge2}$ in $\Omega$
such that $-\log f_n\in\mathcal R_{m_n}$ and
\[
 \lim_{n\to\infty}|a_n(f_n)|=\frac2e
\]
if and only if
\[
 \lim_{n\to\infty}\frac{m_n}{n}=1,
\]
where $a_n(f)$ denotes the $n$th Taylor coefficient of $f$.
\end{thm}

\begin{proof}
The necessity follows immediately from Theorem~\ref{main}.

To prove sufficiency, we establish a quantitative converse.
Fix $1\le m<n$ and let $E$ be any set of $m$ distinct $n$th
roots of unity. Define
\[
 f_E(z)=\exp\!\left(-\frac1n\sum_{\tau\in E}
                     \frac{\tau+z}{\tau-z}\right).
\]
Clearly, $-\log f_E\in\mathcal R_m$. We claim that
\begin{equation}\label{asymptotic-gap}
 \frac1{15}\left(1-\frac mn\right)
 \le \frac2e-|a_n(f_E)|
 \le 2\left(1-\frac mn\right).
\end{equation}

The lower bound follows from Theorem~\ref{main}. For the
upper bound, let $E^c$ denote the set of the remaining
$n$th roots of unity and put $g=f_{E^c}$. Then
$g(0)=e^{-(1-m/n)}$ and
\begin{equation}\label{extremal-product}
 f_E(z)g(z)
 =\exp\!\left(-\frac{1+z^n}{1-z^n}\right)
 =\frac1e-\frac2e z^n+O(z^{2n}).
\end{equation}

Since $1-\Re g\ge0$ almost everywhere on $\T$, the modulus
of its $n$th Fourier coefficient cannot exceed its mean.%
\footnote{Both $f_E$ and $g$ have unimodular radial limits
except possibly at the $n$th roots of unity. By Cauchy's
integral formula and dominated convergence, their Taylor
coefficients agree with the corresponding Fourier coefficients
of their boundary values. The same holds for any polynomial
in $f_E$ and $g$. In particular, since $n\ge1$, the $n$th
Fourier coefficient of $1-\Re g$ is $-a_n(g)/2$.}
Thus
\[
 \frac12|a_n(g)|\le 1-g(0).
\]
Multiplying \eqref{extremal-product} by $g$ and comparing
the coefficients of $z^n$, we obtain
\[
 |a_n(f_Eg^2)|
 =\frac1e\,|a_n(g)-2g(0)|
 \le\frac2e.
\]
On the other hand, the identity
\[
 2f_Eg=f_E+f_Eg^2-f_E(1-g)^2
\]
together with \eqref{extremal-product} gives
\begin{align*}
 \frac4e
 &\le |a_n(f_E)|+|a_n(f_Eg^2)|
       +\bigl|a_n\bigl(f_E(1-g)^2\bigr)\bigr|\\
 &\le |a_n(f_E)|+\frac2e
       +\frac1{2\pi}\int_0^{2\pi}|1-g(e^{it})|^2\dd t.
\end{align*}
Here we used the fact that $|f_E|=1$ almost everywhere
on $\T$. Since $g$ is also an inner function and $g(0)>0$,
\[
 \frac1{2\pi}\int_0^{2\pi}|1-g(e^{it})|^2\dd t
 =2(1-g(0))
 =2\bigl(1-e^{-(1-m/n)}\bigr)
 \le 2\left(1-\frac mn\right).
\]
This proves \eqref{asymptotic-gap}.

For each $n\ge2$, choose any $m_n$ distinct $n$th roots
of unity and denote their set by $E_n$. Taking $f_n=f_{E_n}$
in \eqref{asymptotic-gap}, we conclude that
$|a_n(f_n)|\to2/e$ whenever $m_n/n\to1$.
\end{proof}

\begin{rem}
The two-sided estimate \eqref{asymptotic-gap} shows that
the dependence on $1-m/n$ in Theorem~\ref{main} is of the
correct order. In particular, deleting a single atom from
the extremal measure yields an asymptotically extremal
sequence satisfying
\[
 \frac1{15n}\le\frac2e-|a_n(f_n)|\le\frac2n.
\]
\end{rem}

\begin{proof}[Proof of Conjecture~\ref{krzyz}]
Fix $n\ge1$. Since the function
\[
 f_n(z)=\exp\!\left(\frac{z^n-1}{z^n+1}\right)
 =\frac{1}{e}+\frac{2}{e}z^n+O(z^{2n})
\]
belongs to $\Omega$, we have
$\sup_{f\in\Omega}|a_n|\ge2/e$.
To see that the supremum is attained, take a maximizing sequence.
By Montel's theorem~\cite[p.~224, Theorem~15]{Ahl79},
a subsequence converges locally uniformly to a holomorphic
function $f$ with $|f|\le1$. The Taylor coefficients converge
by Cauchy's formula~\cite[p.~120, (24)]{Ahl79}.
Thus $|a_n|\ge2/e$, so $f$ is nonconstant. The maximum
modulus principle~\cite[ p.~134, Theorem~12]{Ahl79} gives
$|f|<1$, and Hurwitz's theorem~\cite[p.~178, Theorem~2]{Ahl79}
shows that $f$ has no zeros. Hence $f\in\Omega$.

Now let $f\in\Omega$ be any extremal function. By Theorem~\ref{HSZ},
we have $-\log f\in\mathcal R_m$ for some $1\le m\le n$.
If $m<n$, then Theorem~\ref{main} gives
\[
 \frac{2}{e}\le |a_n|
 \le\frac{2}{e}-\frac{1}{15}\left(1-\frac{m}{n}\right)
 <\frac{2}{e},
\]
a contradiction. Hence $m=n$. Theorem~\ref{full-degree}
now yields Conjecture~\ref{krzyz}, including the characterization
of all extremal functions.
\end{proof}
\begin{rem}
While polishing this paper, the author became
aware of a recent preprint by Mira~\cite{Mir26}, who claims
to have proved Conjecture~\ref{krzyz}. Our approach differs
fundamentally from Mira's in its overall strategy. We follow
the program proposed by Agler and McCarthy~\cite{AM21} and
complete it by establishing the full degree condition.
Moreover, Theorem~\ref{main} yields a stronger quantitative
estimate that depends explicitly on the number of atoms and
holds without any assumption of extremality.
\end{rem}
\subsection{Overview of the proof}\label{overview}

The factor $1-m/n$ in Theorem~\ref{main} comes from counting
periods. Put $T=2\pi n$ and $\rho(q)=\max\{\cos q-5/8,0\}$.
For $1\le m<n$ and $-\log f\in\mathcal R_m$, we shall prove that
\begin{equation}\label{period-bound}
 T\left(\frac2e-|a_n|\right)
 \ge (n-m)\int_0^{2\pi}\rho(q)\dd q .
\end{equation}
There are $n$ full periods of $\rho$ on a circle of length $T$.
After a variational reduction, each atom gives one interval on
the circle, and the intervals are pairwise disjoint. We shall
express the left-hand side of \eqref{period-bound} as the sum of
two nonnegative integrals. In the first integral the integrand
dominates $\rho$ outside the intervals. On each interval the
shortfall in the integral is at most one period of $\rho$,
as \eqref{one-period} shows.

We first express $a_n$ as an average. For the moment, $m$ and
$n$ may be arbitrary positive integers. Fix a branch of $-\log f$
in $\mathcal R_m$ and write $\tau_\ell=e^{ix_\ell/n}$. For
$\Im z>0$, set
\[
 Q(z)=z+i\log f(e^{iz/n})
     =z+a+\sum_{\ell=1}^{m}w_\ell\cot\frac{z-x_\ell}{2n}.
\]
The cotangent sum extends $Q$ meromorphically to $\mathbb C$,
with poles at $x_\ell$ modulo $T$. Since
$e^{-iQ(z)}=e^{-iz}f(e^{iz/n})$, Cauchy's formula on the circle
of radius $e^{-y/n}$ gives, for $y>0$,
\begin{equation}\label{phase-average}
 a_n=\frac1T\int_0^T e^{-iQ(x+iy)}\dd x .
\end{equation}
For $0<y\le1$ the integrand is bounded in modulus by $e$ and
converges as $y\downarrow0$ except at the poles of $Q$. Dominated
convergence~\cite[p.~321, Theorem~11.32]{Rud76} gives
\eqref{phase-average} at $y=0$. In real integrals involving
$Q(x)$, the integrand may be assigned arbitrary finite values
at the poles.

\begin{lem}\label{variation}
Fix $n\ge2$. If \eqref{period-bound} fails for some $m<n$, then
there is a counterexample for the same $n$ with $a_n=-|a_n|$
such that $Q'$ takes a nonnegative value in every gap between
consecutive poles.
\end{lem}

The condition on $Q'$ in Lemma~\ref{variation} allows us to
deform the real line into a curve along which $Q$ is real and
strictly increasing. Each connected component of the curve in
the open upper half-plane lies over an interval containing
exactly one pole. The images of the components under $Q$ form
the family of intervals in Lemma~\ref{intervals}.

For a bounded open interval $I$ and a bounded continuous function
$F$ on $\R$, let $H_IF$ denote the bounded harmonic function on
$\mathbb C\setminus(\R\setminus I)$ with boundary values $F$ on
both sides of the slits.

\begin{lem}\label{intervals}
Suppose that $Q'$ takes a nonnegative value in every gap between
consecutive poles. There is a $T$-periodic family of pairwise
disjoint bounded open intervals, $m$ per period, with the following
property. For any continuous real-valued $2\pi$-periodic function
$F$ of mean $1/e$, set
\begin{equation}\label{companion}
 G(q)=2F(q)+\cos q
\end{equation}
and define
\begin{equation}\label{loss}
 L(q)=
 \begin{cases}
 G(q)-H_IF(q),&q\in I\text{ for some interval }I\text{ in the family},\\
 G(q)-F(q),&q\text{ lies outside all the intervals}.
 \end{cases}
\end{equation}
Then $L$ is continuous and $T$-periodic, and
\begin{equation}\label{gap}
 T\left(\frac2e+\Re a_n\right)
   =\int_0^T L(q)\dd q+\int_0^T L(Q(x))\dd x .
\end{equation}
\end{lem}

The constant $2/e$ in \eqref{gap} is the mean of $G$. The term $\Re a_n$ arises from \eqref{companion} and
\eqref{phase-average}, which give
\[
 \int_0^T (G-2F)(Q(x))\dd x
 =\int_0^T\cos Q(x)\dd x=T\Re a_n .
\]
The intervals in Lemma~\ref{intervals} depend on $f$. The main
analytic step is to find a single $F$, independent of $f$ and $n$,
for which we can control $H_IF$ on every bounded open interval $I$.

\begin{lem}\label{all}
There is a continuous even $2\pi$-periodic function $F$ of
mean $1/e$ such that $G$ in \eqref{companion} satisfies
\begin{equation}\label{lower-G}
 G(q)\ge\max\{F(q),5/8\}\qquad(q\in\R).
\end{equation}
Moreover, for every bounded open interval $I$,
\begin{subequations}\label{compare}
\begin{align}
 H_IF(q)&\le G(q) &&(q\in I),\label{compare-all}\\
 H_IF(q)&\le\frac58
   &&(q\in I,\ \operatorname{dist}(q,\partial I)\ge\pi).
   \label{compare-interior}
\end{align}
\end{subequations}
\end{lem}

The equality case for $n=1$ suggests how to choose $F$.
Take $\log f(z)=(z+1)/(z-1)$. Then $Q(z)=z+\cot(z/2)$ and
$Q'(\pi)=1/2$, so Lemma~\ref{intervals} applies. If $F$ satisfies
\eqref{lower-G} and \eqref{compare-all}, then \eqref{loss} gives
$L\ge0$. Since $a_1=-2/e$, the sum of the two nonnegative
integrals in \eqref{gap} is zero. In particular,
$\int_0^{2\pi}L(q)\dd q=0$, and continuity forces $L\equiv0$.
Thus \eqref{loss} requires $H_IF=G$ on the interval associated
with the atom at $1$ and $F=G$ on the rest of the circle.
We use the one-atom case to construct $F$ in Section~\ref{profile}.

\begin{proof}[Proof of Theorem~\ref{main}]
Suppose that \eqref{period-bound} fails. By Lemma~\ref{variation}
we may choose a counterexample with $a_n=-|a_n|$ for which the
hypothesis of Lemma~\ref{intervals} holds. Use the intervals
from Lemma~\ref{intervals} and the function $F$ from Lemma~\ref{all}
in \eqref{loss}. By \eqref{lower-G} and \eqref{compare-all},
$L\ge0$ on $\R$. We may therefore discard the integral of
$L(Q(x))$ in \eqref{gap} to obtain
\begin{equation}\label{deficit}
 T\left(\frac2e-|a_n|\right)\ge\int_0^T L(q)\dd q .
\end{equation}

Outside the intervals, \eqref{companion} and \eqref{loss} give
$2L(q)=G(q)+\cos q$. Since $G\ge0$ and $\cos q\le1$, we have
$L(q)\ge\tfrac12\cos q\ge\cos q-5/8$. As $L\ge0$, we conclude that
\begin{equation}\label{outside}
 L(q)\ge\rho(q)\qquad\text{outside the intervals}.
\end{equation}
Now fix an interval $I=(l,r)$ from Lemma~\ref{intervals}.
By \eqref{companion} and \eqref{lower-G},
$G(q)+\cos q=2(G(q)-F(q))\ge0$. At distance at least $\pi$
from both endpoints, \eqref{loss} and \eqref{compare-interior}
give $L(q)\ge G(q)-5/8\ge-\cos q-5/8$. Hence
\begin{equation}\label{inside}
 L(q)\ge\max\{-\cos q-5/8,0\}=\rho(q+\pi)
 \qquad(l+\pi\le q\le r-\pi).
\end{equation}

We claim that
\begin{equation}\label{one-period}
 \int_I L(q)\dd q
 \ge\int_I\rho(q)\dd q-\int_0^{2\pi}\rho(q)\dd q .
\end{equation}
If $r-l\ge2\pi$, integration of \eqref{inside} gives
\[
 \int_I L(q)\dd q
 \ge\int_{l+\pi}^{r-\pi}\rho(q+\pi)\dd q
 =\int_{l+2\pi}^r\rho(q)\dd q .
\]
The omitted interval $(l,l+2\pi)$ accounts for exactly one
period of $\rho$. If $r-l<2\pi$, the right-hand side of
\eqref{one-period} is nonpositive because $\rho\ge0$ is
$2\pi$-periodic.

For example, take $I=(-\pi,5\pi)$. The estimate \eqref{inside}
applies on $[0,4\pi]$. Translating this interval by $\pi$ gives
$[\pi,5\pi]$, leaving just $(-\pi,\pi)$ to be subtracted in
\eqref{one-period}. Figure~\ref{fig:period} illustrates the change
of variable.

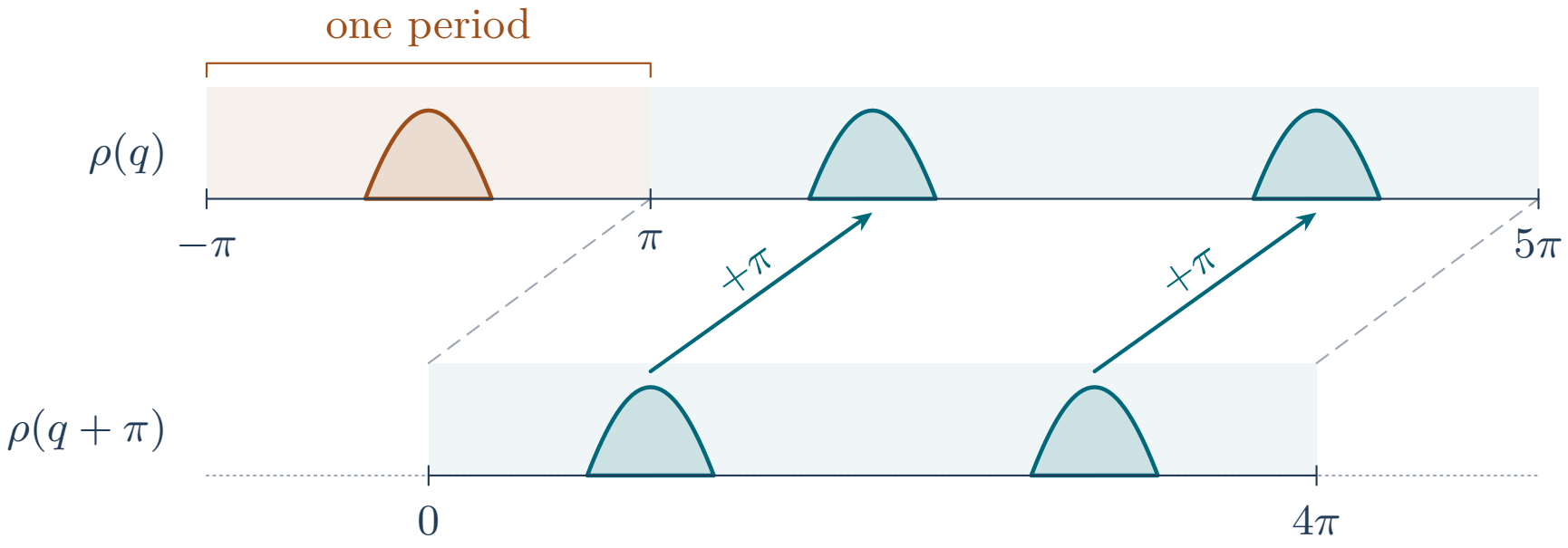
\begin{figure}[htbp]
\centering
\begin{tikzpicture}[proof diagram,x=1.62cm,y=1cm]
  \fill[curveochre!8] (-1,2.02) rectangle (1,2.84);
  \fill[curveblue!6] (1,2.02) rectangle (5,2.84);
  \fill[curveblue!6] (0,0) rectangle (4,0.82);
  \foreach \a/\b in {0/1,4/5}
    \draw[curveink!45,densely dashed] (\a,0.82)--(\b,2.02);
  \foreach \a/\b/\c in {0/2.02/curveochre,2/2.02/curveblue,
                          4/2.02/curveblue,1/0/curveblue,3/0/curveblue}{
    \begin{scope}[shift={(\a,\b)}]
      \filldraw[fill=\c!20,draw=\c,line width=0.85pt]
        plot[domain=-0.2851:0.2851,samples=35]
        (\x,{1.72*(cos(180*\x)-0.625)}) -- cycle;
    \end{scope}
  }
  \draw (-1,2.02)--(5,2.02);
  \draw[curveink!45,densely dotted] (-1,0)--(5,0);
  \draw (0,0)--(4,0);
  \node[anchor=east] at (-1.10,2.35) {$\rho(q)$};
  \node[anchor=east] at (-1.10,0.33) {$\rho(q+\pi)$};
  \foreach \a/\b in {-1/{-\pi},1/{\pi},5/{5\pi}}
    \draw (\a,2.09)--(\a,1.95) node[below=1pt] {$\b$};
  \foreach \a/\b in {0/0,4/{4\pi}}
    \draw (\a,0.07)--(\a,-0.07) node[below=1pt] {$\b$};
  \draw[curveochre] (-1,2.91)--(-1,3.01)--(1,3.01)--(1,2.91);
  \node[curveochre,above] at (0,3.01) {one period};
  \foreach \a in {1,3}
    \draw[curveblue,->,line width=0.8pt]
      (\a,0.76)--node[above,sloped,inner sep=2pt] {$+\pi$}
      (\a+1,1.92);
\end{tikzpicture}
\caption{The translation in \eqref{one-period} for $I=(-\pi,5\pi)$.
The area under the lower graph equals the area under the upper
graph over $[\pi,5\pi]$.}
\label{fig:period}
\end{figure}

Both $L$ and $\rho$ are $T$-periodic. We may therefore integrate
over a period starting at an interval endpoint, so that no
interval is split in two. Applying \eqref{one-period} on each
of the $m$ intervals and \eqref{outside} on their complement,
we obtain from \eqref{deficit}
\begin{align*}
 T\left(\frac2e-|a_n|\right)
 &\ge\int_0^T L(q)\dd q\\
 &\ge\int_0^T\rho(q)\dd q-m\int_0^{2\pi}\rho(q)\dd q\\
 &=(n-m)\int_0^{2\pi}\rho(q)\dd q,
\end{align*}
contrary to the assumed failure of \eqref{period-bound}.

Finally, by periodicity and the definition of $\rho$,
\[
 \frac1{2\pi}\int_0^{2\pi}\rho(q)\dd q
 \ge\frac1{2\pi}\int_{-1}^{1}(\cos q-5/8)\dd q
 =\frac{\sin 1-5/8}{\pi}>\frac1{15},
\]
where we used $\pi<22/7$ and the alternating series bound
$\sin 1>1-1/3!+1/5!-1/7!>0.84$. Dividing \eqref{period-bound}
by $T=2\pi n$ now proves Theorem~\ref{main}.
\end{proof}

\subsection{Organization of this paper}

Section~\ref{phase} proves Lemma~\ref{variation} by varying
the masses and locations of the atoms. We then construct the
intervals and derive \eqref{gap} from the two boundary integral
identities in Lemma~\ref{law}. Section~\ref{profile} constructs
$F$, proves \eqref{lower-G}, and establishes \eqref{compare-all}
for intervals meeting at most one translate of $(-R,R)$, where
$R=1+\pi/2$ and the translations are by multiples of $2\pi$.
Section~\ref{comparison} completes the proof of
\eqref{compare}. Lemmas~\ref{rays} and~\ref{B-estimates}
give the estimates on the two exterior rays needed for
\eqref{compare-interior}. Near an endpoint, the variation
formulas in Lemma~\ref{endpoint-variation} reduce
\eqref{compare-all} to Lemma~\ref{single}.

\subsection{Formalization in Lean 4}\label{lean}

The main results of this paper have been formally verified
in Lean~4. The formalization covers Theorems~\ref{HSZ},
\ref{full-degree}, \ref{main}, and~\ref{asymptotic}, as well
as Conjecture~\ref{krzyz}, including the characterization
of all extremal functions. The complete source code and
instructions for verifying the proofs are available in
the author's repository~\cite{Zha26b}.

\subsection{Acknowledgments and AI tools disclosure}

The author is grateful to Alexandre Eremenko and John McCarthy for their helpful suggestions.

This work was supported by the China Scholarship Council.

ChatGPT 6.3 Astra  was used for English-language editing and proofreading, and as an
exploratory tool for discussing possible approaches to selected parts of
the argument.  The mathematical arguments and proofs in the original manuscript were
independently developed, checked, and written by the author.

The Lean~4 formalization in~\cite{Zha26b} was generated using
OpenAI's Codex and checked by the Lean kernel.
\section{An interval for each atom}\label{phase}

\subsection{Variation of the atoms}

We retain the notation of Section~\ref{overview}. The poles of
$Q$ are the points $x_\ell$ modulo $T=2\pi n$. When $m=1$, the
only gap is the interval between two consecutive translates of
the pole.

\begin{proof}[Proof of Lemma~\ref{variation}]
Suppose that \eqref{period-bound} fails for a fixed $n$, and
let $m$ be the smallest number of atoms among all counterexamples
for this $n$. Choose a counterexample $f_0$ with exactly $m$
atoms. Multiplying $f_0$ by a unimodular constant if necessary,
we may assume that $a_n(f_0)=-|a_n(f_0)|$.

Choose $\epsilon$ so that
\[
 0<\epsilon<|a_n(f_0)|-\frac2e
             +\frac{n-m}{T}\int_0^{2\pi}\rho(q)\dd q.
\]
We maximize
\begin{equation}\label{perturbed}
 -\Re a_n+\epsilon e^{-t},
 \qquad t=\sum_{\ell=1}^{m}w_\ell,
\end{equation}
over all positive measures supported on at most $m$ points of
$\T$, allowing also the zero measure, and over $a$ modulo $2\pi$.

A maximizer exists. Indeed, on $|z|=1/2$ we have
$\Re(-\log f(z))\ge t/3$, since each kernel in $-\log f$
has real part $(1-|z|^2)/|\tau_\ell-z|^2\ge1/3$ before
multiplication by $w_\ell$. Cauchy's estimate
\cite[p.~122, (25)]{Ahl79} gives
\[
 |a_n|\le 2^ne^{-t/3}.
\]
The expression in \eqref{perturbed} tends to zero uniformly
as $t\to\infty$ and is positive at $f_0$.
It therefore suffices to maximize over a bounded closed range
of $t$. Allowing zero masses and coincident atoms makes the
parameter space compact. On $|z|=1/2$ the function $f$ depends
continuously on the parameters, so the same holds for $a_n$.

At any maximizer, comparison with $f_0$ gives
$-\Re a_n+\epsilon e^{-t}\ge |a_n(f_0)|$.
Since $\epsilon e^{-t}\le\epsilon$, we obtain
\[
 -\Re a_n\ge |a_n(f_0)|-\epsilon
 >\frac2e-\frac{n-m}{T}\int_0^{2\pi}\rho(q)\dd q.
\]
The right-hand side is positive and increases with $m$, since
$0<(2\pi)^{-1}\int_0^{2\pi}\rho(q)\dd q\le 3/8<2/e$.
The zero measure gives $a_n=0$, and any smaller positive
number of atoms would contradict the minimality of $m$.
Thus every maximizer has exactly $m$ distinct atoms of
positive mass. Fix a maximizer. Maximization over $a$ gives
$a_n=-|a_n|$.

We claim that all the zeros of $Q'$ are real. To prove the
claim, put $\zeta=e^{iz/n}$ and write
\begin{equation}\label{phase-prime}
 \begin{aligned}
 Q'(z)
 &=1-\frac1{2n}\sum_{\ell=1}^{m}
             w_\ell\csc^2\frac{z-x_\ell}{2n}\\
 &=1+\frac2n\sum_{\ell=1}^{m}
       \frac{w_\ell\tau_\ell\zeta}{(\tau_\ell-\zeta)^2}.
 \end{aligned}
\end{equation}
As a rational function of $\zeta$, the derivative $Q'$ has
$m$ double poles and takes the value $1$ at both zero and
infinity. Replacing $\zeta$ by $1/\bar\zeta$ in the rational
expression in \eqref{phase-prime} conjugates its value, since
$|\tau_\ell|=1$. Thus its zeros off $\T$ occur in pairs
$\alpha$ and $1/\bar\alpha$.

Suppose that such a pair exists, with $0<|\alpha|<1$. Set
\[
 \beta=\frac{\zeta-\alpha}{1-\bar\alpha\zeta},
 \qquad
 b_1=\frac{\beta+\beta^{-1}}2,
 \qquad
 b_2=\frac{\beta-\beta^{-1}}{2i}.
\]
Both $b_1$ and $b_2$ are real for real $z$, and
\begin{equation}\label{variation-relations}
 b_1^2+b_2^2=1,\qquad b_1b_1'+b_2b_2'=0.
\end{equation}
Here and throughout the proof, primes denote differentiation
with respect to $z$.

For $\nu=1,2$, consider the variation
\begin{equation}\label{atom-variation}
 x_\ell(s)=x_\ell-sb_\nu(x_\ell),\qquad
 w_\ell(s)=w_\ell\bigl(1-sb_\nu'(x_\ell)\bigr).
\end{equation}
For sufficiently small $|s|$, the masses remain positive and
the atoms remain distinct. We also allow $a$ to depend affinely
on $s$. A dot with subscript $\nu$ denotes differentiation at
$s=0$ along the $\nu$th variation.

We first choose the slope of $a(s)$ so that
\begin{equation}\label{first-variation}
 \dot Q_\nu=Q'b_\nu.
\end{equation}
The zeros of $Q'$ at $\alpha$ and $1/\bar\alpha$ cancel the
poles of $b_\nu$. At each $x_\ell$, differentiation of
\eqref{atom-variation} shows that $\dot Q_\nu$ and $Q'b_\nu$
have the same principal part,
\[
 -2nw_\ell\left(
 \frac{b_\nu(x_\ell)}{(z-x_\ell)^2}
 +\frac{b_\nu'(x_\ell)}{z-x_\ell}\right).
\]
Consequently, $\dot Q_\nu-Q'b_\nu$ is a rational function of
$\zeta$ without poles on the Riemann sphere. The difference is
constant and real on the real axis. Adjusting the slope of
$a(s)$ gives \eqref{first-variation}.

We next show that
\begin{equation}\label{second-variation}
 \sum_{\nu=1}^2\dot Q_\nu^2=(Q')^2,\qquad
 \sum_{\nu=1}^2\ddot Q_\nu=Q''.
\end{equation}
The identity for the first derivatives follows immediately from
\eqref{first-variation} and \eqref{variation-relations}.
For the second derivatives, differentiating the $\ell$th
summand of $Q$ twice along \eqref{atom-variation} gives
\[
 w_\ell\left(
 b_\nu(x_\ell)^2\frac{d^2}{dz^2}
 -2b_\nu(x_\ell)b_\nu'(x_\ell)\frac{d}{dz}
 \right)\cot\frac{z-x_\ell}{2n}.
\]
Summing over $\nu$ and using \eqref{variation-relations}
eliminates the first derivative and leaves the second derivative
of the original summand. Since $a(s)$ is affine, the identity
for $\ddot Q_\nu$ follows.

By \eqref{second-variation}, the sum of the second variations
of $e^{-iQ}$ is
\[
 e^{-iQ}\left(
 -i\sum_{\nu=1}^2\ddot Q_\nu
 -\sum_{\nu=1}^2\dot Q_\nu^2\right)
 =e^{-iQ}\bigl(-iQ''-(Q')^2\bigr)
 =\frac{d^2}{dz^2}e^{-iQ}.
\]
The integral of a derivative of a $T$-periodic function over
one period vanishes. Differentiating \eqref{phase-average}
twice at a fixed height $y>0$ is legitimate because the
integrand and its first two derivatives in $s$ are continuous
on a compact period segment for all sufficiently small $|s|$.
Writing $a_{n,\nu}(s)$ for the coefficient along variation $\nu$,
we obtain
\begin{equation}\label{coefficient-variation}
 \sum_{\nu=1}^2\ddot a_{n,\nu}=0.
\end{equation}

It remains to examine the perturbation in \eqref{perturbed}.
As $\zeta\to0$, we have
\[
 Q(z)-z\longrightarrow a-it,\qquad Q'(z)\longrightarrow1.
\]
The rational function $\dot Q_\nu$ of $\zeta$ is regular at
zero and has value $\dot a_\nu-i\dot t_\nu$ there. Taking
imaginary parts in \eqref{first-variation} at $\zeta=0$ gives
\[
 \dot t_\nu=-\lim_{\zeta\to0}\Im b_\nu.
\]
Since $\beta\to-\alpha$, the definitions of $b_1$ and $b_2$
yield
\[
 \dot t_1^2+\dot t_2^2
 =\frac14\left(\frac1{|\alpha|}-|\alpha|\right)^2>0.
\]
Along each variation in \eqref{atom-variation}, the total mass
$t$ is affine in $s$. By \eqref{coefficient-variation}, the sum
of the second derivatives of \eqref{perturbed} is therefore
\[
 \epsilon e^{-t}\bigl(\dot t_1^2+\dot t_2^2\bigr)>0.
\]
At a maximum, the second derivative along each admissible
variation must be nonpositive. We have reached a contradiction.

Thus all $2m$ zeros of the rational function in
\eqref{phase-prime}, counted with multiplicity, lie on $\T$.
Equivalently, $Q'$ has $2m$ real zeros in each period.

Finally, \eqref{phase-prime} and the identity
\[
 \frac{d^2}{du^2}\csc^2u
 =2\csc^2u\bigl(1+3\cot^2u\bigr)>0
\]
show that $Q'''(x)<0$ in every gap. Thus $Q'$ is strictly
concave and tends to $-\infty$ at both ends. If its maximum
is positive, it has two simple zeros. If the maximum is zero,
the unique zero is double, since $Q''$ vanishes there and
$Q'''<0$. A negative maximum gives no zero. The $m$ gaps
account for $2m$ zeros counted with multiplicity, so the
maximum in each gap is nonnegative.
\end{proof}

\subsection{A real level curve}

We now assume that $Q'$ takes a nonnegative value in every gap
between consecutive poles. Our aim is to construct a curve along
which $Q$ is real and strictly increasing.

For $y>0$, the partial fraction expansion of the cotangent
\cite[p.~189, (11)]{Ahl79} gives
\begin{equation}\label{phase-imaginary}
 \frac{\Im Q(x+iy)}{y}
 =1-\sum_{\ell=1}^{m}\sum_{k\in\Z}
 \frac{2nw_\ell}{(x-x_\ell-kT)^2+y^2}.
\end{equation}
For each $\ell$, the summands are $O(k^{-2})$ as $|k|\to\infty$,
uniformly on compact subsets of the upper half-plane.
For fixed $x$, the right-hand side of \eqref{phase-imaginary}
is strictly increasing in $y$. It tends to $1$ as $y\to\infty$,
since $Q(x+iy)-(x+iy)$ remains bounded.
As $y\downarrow0$, its limit is $Q'(x)$ if $x$ is not a pole
and $-\infty$ otherwise.

Consequently, if $x$ is a pole or $Q'(x)<0$, there is a unique
$Y(x)>0$ satisfying
\begin{equation}\label{level-curve}
 \Im Q(x+iY(x))=0.
\end{equation}
At all other points we set $Y(x)=0$.

Uniqueness gives $T$-periodicity. To check continuity, fix a
point $x$ with $Y(x)>0$. The right-hand side of
\eqref{phase-imaginary} has opposite signs just below and just
above $Y(x)$, and the signs persist for nearby abscissae. If
$Y(x)=0$, the right-hand side is positive at every height
$\varepsilon>0$, so $Y<\varepsilon$ near $x$.
Thus $Y$ is continuous. The strict concavity of $Q'$ implies
that in each gap the set $\{Q'\ge0\}$ is a nonempty closed
interval, possibly a point. Every component of $\{Y>0\}$
therefore contains exactly one pole.

We check rectifiability at the endpoints of each component.
Write $A(x,h)$ for the right-hand side of
\eqref{phase-imaginary} with $h=y^2$. Near the graph
$h=Y(x)^2$ the denominators are nonzero and the series and
its derivatives converge locally uniformly. Since $A_h>0$,
the implicit function theorem~\cite[p.~224, Theorem~9.28]{Rud76}
gives smoothness of $Y$ wherever $Y>0$.

At an endpoint $x_0$ we have $A(x_0,0)=Q'(x_0)=0$.
The equation $A(x,h)=0$ defines a smooth function $h=h(x)$
across $x_0$, equal to $Y^2$ on the component side. Since
$A(x,0)=Q'(x)$ near $x_0$,
\[
 0=Q'(x)+h(x)\int_0^1 A_h(x,\theta h(x))\dd\theta .
\]
The integral is smooth and strictly positive. Thus $h$ has
the same order of vanishing as $Q'$ at $x_0$. On the component
side, $Y(x)$ is $|x-x_0|^{1/2}$ or $|x-x_0|$ times a smooth
positive factor. In the first case $|x-x_0|^{1/2}$ is a smooth
parameter for the arc. In both cases $Y'$ is locally integrable
up to the endpoint. There are finitely many arcs per period,
so the graph is piecewise smooth and $Y$ is locally absolutely
continuous.

Define
\begin{equation}\label{real-coordinate}
 \chi(x)=Q(x+iY(x)).
\end{equation}
We claim that $\chi$ is a strictly increasing homeomorphism
of $\R$ onto $\R$.

At a point where $Y(x)>0$, differentiation of
\eqref{phase-imaginary} with respect to $y$, followed by
\eqref{level-curve}, gives
\[
 \Re Q'(x+iY(x))
 =\left.\frac{\partial}{\partial y}\Im Q(x+iy)
   \right|_{y=Y(x)}>0.
\]
Differentiating \eqref{real-coordinate} and using the fact that
$\chi$ is real, we obtain
\begin{equation}\label{chi-derivative}
 \chi'(x)
 =\frac{|Q'(x+iY(x))|^2}{\Re Q'(x+iY(x))}>0
 \qquad\text{if }Y(x)>0.
\end{equation}
On the interior of $\{Y=0\}$ we have $\chi'=Q'>0$.
There are only finitely many endpoints in each period, so
continuity and \eqref{chi-derivative} imply that $\chi$ is
strictly increasing on $\R$. Moreover,
\[
 \chi(x+T)=\chi(x)+T,
\]
which proves the claim.

The images under $\chi$ of the components of $\{Y>0\}$ are
therefore pairwise disjoint bounded open intervals. The family
is $T$-periodic and contains exactly $m$ intervals per period.

\subsection{Two boundary integral identities}

We first describe the conformal maps used in the proof of
Lemma~\ref{law}.

For a bounded open interval $I=(l,r)$, let $\phi$ be the
conformal map from $\mathbb C\setminus(\R\setminus I)$ onto
$\D$ determined by
\begin{equation}\label{slit-map}
 \frac{1+\phi(z)}{1-\phi(z)}
 =\sqrt{\frac{z-l}{r-z}},
\end{equation}
where the square root is positive on $I$. The right-hand side
of \eqref{slit-map} maps the slit plane conformally onto the
right half-plane. In particular, $\phi$ maps $I$ onto $(-1,1)$.

For a bounded continuous function $u$ on $\R$, the Poisson
formula in the right half-plane gives
\begin{equation}\label{poisson}
 H_Iu(q)
 =\frac{\sqrt{(q-l)(r-q)}}{\pi}
  \int_{\R\setminus I}
  \frac{u(t)\dd t}{|t-q|\sqrt{(t-l)(t-r)}},
 \qquad q\in I.
\end{equation}
We give the change of variables, since in our application $u$
is periodic and need not have a limit at infinity. Write
$w=\sqrt{(z-l)/(r-z)}$. On the imaginary axis the boundary
data become
\[
 u\left(\frac{l-r\xi^2}{1-\xi^2}\right)
 \quad\text{at }w=i\xi,\qquad \xi\ne\pm1.
\]
At $\xi=\pm1$ we may assign any bounded values. The half-plane
Poisson kernel at $w=\sigma+i\beta$, $\sigma>0$, is
\[
 \frac{1}{\pi}\frac{\sigma}{\sigma^2+(\xi-\beta)^2}.
\]
It has mass one, and its mass outside every neighborhood of
a finite boundary point tends to zero as $w$ approaches that
point~\cite[p.~145, (7.1) and Proposition~7.2]{ABR01}.
Thus the integral is bounded and has the prescribed limit
at every continuity point of the data. On compact subsets
of the half-plane the kernel and its derivatives through
order two are bounded by $C/(1+\xi^2)$, so differentiation
under the integral proves harmonicity. This argument uses
the proof of \cite[p.~147, Theorem~7.3]{ABR01} only at
continuity points and requires no limit at $\xi=\pm1$.

For uniqueness, apply the Poisson representation
\cite[p.~148, Theorem~7.5]{ABR01} to $w\mapsto U(w+\varepsilon)$,
where $U$ is any bounded harmonic solution in the right
half-plane. At a fixed interior point the kernel is integrable
and $|U(\varepsilon+i\xi)|\le\|U\|_\infty$. The boundary
limits exist except possibly at $\xi=\pm1$, so dominated
convergence as $\varepsilon\downarrow0$ proves uniqueness.
For $|\xi|\le M<|w|$ we have
\[
 \frac{\sigma}{\sigma^2+(\xi-\beta)^2}
 \le \frac{|w|}{(|w|-M)^2}.
\]
Thus every fixed compact interval has vanishing Poisson mass
as $|w|\to\infty$. Since the data tend to $u(r)$ as
$|\xi|\to\infty$, the integral tends to $u(r)$. The endpoint
$l$ corresponds to $w=0$, a point of continuity of the data.
Hence $H_Iu$ extends continuously to both endpoints.

For $q\in I$ take $\sigma=\sqrt{(q-l)/(r-q)}$ and $\beta=0$.
The two sides of the slits correspond to
$\xi=\pm\sqrt{(t-l)/(t-r)}$. On each side,
\[
 \frac{\sigma\,|d\xi|}{\sigma^2+\xi^2}
 =\frac{\sqrt{(q-l)(r-q)}\,|dt|}
        {2|t-q|\sqrt{(t-l)(t-r)}}.
\]
Adding the two contributions proves \eqref{poisson}.

We next consider the conformal map associated with an atom.
Fix a component $(x_-,x_+)$ of $\{Y>0\}$ and put
\[
 I=(\chi(x_-),\chi(x_+)).
\]
We claim that $Q$ maps the region
\begin{equation}\label{lower-region}
 x_-<x<x_+,\qquad -Y(x)<y<0
\end{equation}
conformally onto the upper half-plane.

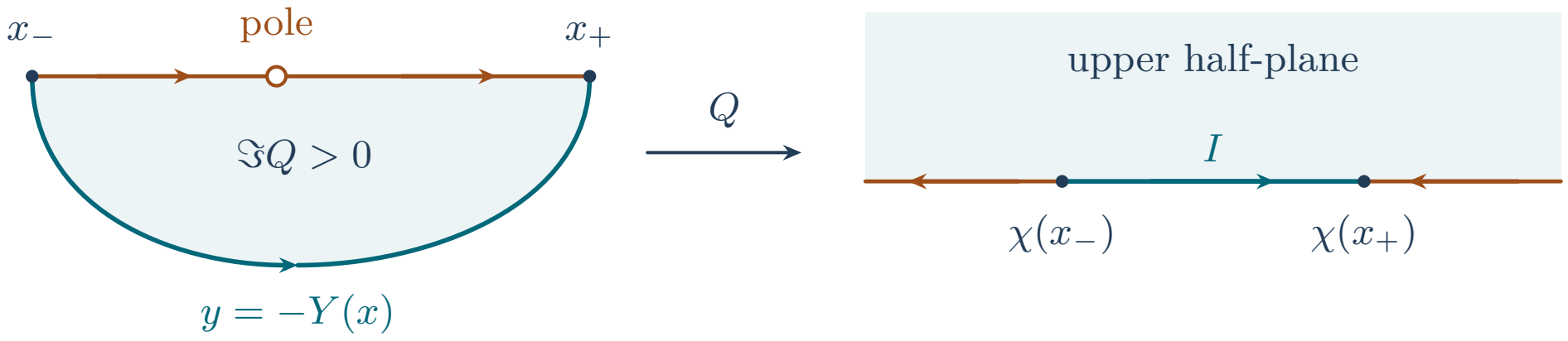
\begin{figure}[htbp]
\centering
\begin{tikzpicture}[proof diagram,x=1cm,y=1cm]
  \fill[curveblue!7] (0,0) -- (4.45,0)
    .. controls (4.45,-1.03) and (3.17,-1.51) .. (2.12,-1.51)
    .. controls (1.07,-1.51) and (0,-1.03) .. (0,0) -- cycle;
  \draw[curveochre,line width=0.9pt] (0,0)--(4.45,0);
  \foreach \a in {0.52,2.95}
    \draw[curveochre,->,line width=0.95pt] (\a,0)--++(0.76,0);
  \draw[curveblue,->,line width=1.05pt] (0,0)
    .. controls (0,-1.03) and (1.07,-1.51) .. (2.12,-1.51);
  \draw[curveblue,line width=1.05pt] (2.12,-1.51)
    .. controls (3.17,-1.51) and (4.45,-1.03) .. (4.45,0);
  \fill (0,0) circle(1.45pt) node[above=3pt] {$x_-$};
  \fill (4.45,0) circle(1.45pt) node[above=3pt] {$x_+$};
  \draw[curveochre,fill=white,line width=0.8pt]
    (1.95,0) circle(2.15pt) node[above=4pt] {pole};
  \node at (2.17,-0.65) {$\Im Q>0$};
  \node[curveblue,below=3pt] at (2.12,-1.51) {$y=-Y(x)$};
  \draw[->,line width=0.75pt] (4.91,-0.61)
    --node[above=2pt] {$Q$} (6.14,-0.61);
  \fill[curveblue!7] (6.65,-0.84) rectangle (12.20,0.51);
  \node at (9.425,0.12) {upper half-plane};
  \draw[curveochre,line width=0.9pt] (6.65,-0.84)--(8.22,-0.84);
  \draw[curveochre,line width=0.9pt] (10.63,-0.84)--(12.20,-0.84);
  \foreach \a in {7.87,11.86}
    \draw[curveochre,->,line width=0.95pt] (\a,-0.84)--++(-0.88,0);
  \draw[curveblue,line width=1.05pt] (8.22,-0.84)--(10.63,-0.84);
  \draw[curveblue,->,line width=1.05pt] (8.93,-0.84)--(9.92,-0.84);
  \node[curveblue,above=1pt] at (9.425,-0.84) {$I$};
  \fill (8.22,-0.84) circle(1.45pt) node[below=4pt] {$\chi(x_-)$};
  \fill (10.63,-0.84) circle(1.45pt) node[below=4pt] {$\chi(x_+)$};
\end{tikzpicture}
\caption{Boundary values of $Q$ in \eqref{lower-region}. The
arrows in the domain indicate increasing $x$. The curved arc
maps from left to right along $I$, and each straight segment
maps from right to left along an exterior ray. For positive
boundary orientation the straight segments are traversed in
the opposite direction.}
\label{fig:phase}
\end{figure}

By \eqref{phase-imaginary} and \eqref{level-curve},
$\Im Q(x+iy)<0$ whenever $0<y<Y(x)$. Since
$Q(\bar z)=\overline{Q(z)}$, we have $\Im Q>0$ in
\eqref{lower-region}. On the lower boundary arc,
\[
 Q(x-iY(x))=\chi(x),
\]
so the arc maps increasingly onto $I$. On the real segment
$(x_-,x_+)$ there is exactly one pole, and $Q'<0$ on either
side of the pole. Hence the two straight boundary segments
map decreasingly onto the two components of $\R\setminus
\overline I$, as illustrated in Figure~\ref{fig:phase}.

The lower arc is traversed from left to right on the positively
oriented boundary of \eqref{lower-region}. On the straight
part the direction is reversed. Thus $Q$ traverses the extended
real line once in the positive direction for the upper half-plane.
The function $(Q-i)/(Q+i)$ is holomorphic on a neighborhood
of the closed region, with a removable singularity of value $1$
at the pole. Its boundary values traverse $\T$ once positively.
For each point of $\D$ the argument principle
\cite[p.~152, Theorem~18]{Ahl79} gives exactly one
preimage, counted with multiplicity. Since $\Im Q>0$ inside,
this proves the claim.

For the remainder of the section, integrals without limits
are taken over one period of length $T$.

\begin{lem}\label{law}
For every continuous $T$-periodic function $u$,
\begin{equation}\label{two}
 2\int u(\chi(x))\dd x
 =\int u(q)\dd q+\int u(Q(x))\dd x.
\end{equation}
For every bounded continuous function $u$ on $\R$ and every
component $(x_-,x_+)$ of $\{Y>0\}$, put
$I=(\chi(x_-),\chi(x_+))$. Then
\begin{equation}\label{balayage}
 \int_{x_-}^{x_+}u(Q(x))\dd x
 =\int_{x_-}^{x_+}H_Iu(\chi(x))\dd x.
\end{equation}
\end{lem}

\begin{proof}
We first prove \eqref{two}. For every nonzero integer $k$,
we claim that
\begin{equation}\label{fourier-contour}
 \int e^{ik\chi(x)/n}(1+iY'(x))\dd x
 =
 \begin{cases}
 0,&k>0,\\[3pt]
 \displaystyle\int e^{ikQ(x)/n}\dd x,&k<0.
 \end{cases}
\end{equation}

The left-hand side of \eqref{fourier-contour} is the integral
of $e^{ikQ(z)/n}\,dz$ along one period of the graph
$z=x+iY(x)$. Since the integrand is holomorphic in the upper
half-plane and $T$-periodic, we can move the contour to a
horizontal line above the graph by Cauchy's theorem
\cite[p.~141, Theorem~15]{Ahl79}. The real portions
of the graph cause no difficulty, since the poles all lie
strictly below the graph.
The integrals along the two vertical sides cancel by periodicity.

If $k>0$, then $Q(z)-z$ remains bounded as $\Im z\to\infty$,
so the integral along the horizontal line tends to zero.
If $k<0$, then at height $y>0$ we have
\[
 |e^{ikQ(z)/n}|
 =e^{-ky/n}|f(e^{iz/n})|^{-k/n}
 \le e^{-ky/n}.
\]
By Cauchy's theorem and periodicity the integral is independent
of the positive height $y$. For $0<y\le1$ the bound is at most
$e^{-k/n}$, and the integrand converges away from the poles.
Dominated convergence as $y\downarrow0$ proves
\eqref{fourier-contour}.

For $k>0$, add \eqref{fourier-contour} with index $-k$ to the
complex conjugate of \eqref{fourier-contour} with index $k$.
The terms containing $Y'$ cancel, and we obtain
\[
 2\int e^{-ik\chi(x)/n}\dd x
 =\int e^{-ikQ(x)/n}\dd x.
\]
Since $\int e^{-ikq/n}\dd q=0$, the identity \eqref{two}
holds for $u(q)=e^{-ikq/n}$. Complex conjugation gives the
positive Fourier modes, and the constant mode is immediate.
Uniform approximation by trigonometric polynomials
\cite[p.~190, Theorem~8.15]{Rud76}, applied to the
$2\pi$-periodic function $\theta\mapsto u(n\theta)$, proves
\eqref{two} for every continuous $T$-periodic function $u$.

We next prove \eqref{balayage}. Let $\phi$ be the conformal
map in \eqref{slit-map}. For each integer $k\ge0$, take
\[
 u(t)=\Re\bigl(\phi(t+i0)^k\bigr).
\]
The boundary values of $\phi$ on opposite sides of the slits
are complex conjugates. Hence $\Re(\phi^k)$ has boundary
values $u$ on both sides. Since $\phi$ is real on $I$,
uniqueness of the bounded harmonic extension gives
\begin{equation}\label{harmonic-test}
 H_Iu(q)=\phi(q)^k,\qquad q\in I.
\end{equation}

To apply Cauchy's theorem at the slit endpoints, first integrate
$\phi(Q(z)+i\varepsilon)^k$ around the boundary of
\eqref{lower-region}, with $\varepsilon>0$. At each finite
boundary value of $Q$ the shift places the argument of $\phi$
in the open upper half-plane. At the pole the composition
also extends holomorphically. Indeed, as $w$ tends to infinity
in the upper half-plane, the quotient $(w-l)/(r-w)=-1+(r-l)/(r-w)$
approaches $-1$ from above. Its square root in \eqref{slit-map}
agrees locally with the branch taking the value $i$ at $-1$.
Thus $\phi(w)$ is holomorphic in $1/w$ near zero on this branch,
with limiting value $i$.
The contour integral vanishes. The boundary has finite length
and the integrand has modulus at most one, so dominated
convergence as $\varepsilon\downarrow0$ gives
\begin{equation}\label{boundary-contour}
 \int_{x_-}^{x_+}\phi(Q(x)+i0)^k\dd x
 =
 \int_{x_-}^{x_+}\phi(\chi(x))^k
              (1-iY'(x))\dd x.
\end{equation}
Since $\phi(\chi(x))$ is real, taking real parts in
\eqref{boundary-contour} and using \eqref{harmonic-test}
proves \eqref{balayage} for $u=\Re(\phi^k)$.

Only the values of $u$ on $\R\setminus I$ enter
\eqref{balayage}, by the boundary correspondence in
Figure~\ref{fig:phase} and formula~\eqref{poisson}.
The map $\phi$ carries the upper sides of the two slits onto
the upper semicircle. The two exterior rays, joined at infinity,
therefore correspond to the interval $[0,\pi]$ under the
parametrization $\phi(t+i0)=e^{i\theta}$. In this parametrization
the functions $\Re(\phi^k)$ become $\cos(k\theta)$.
Every continuous function of $\theta$ on $[0,\pi]$ is a
continuous function of $\cos\theta$. By the Weierstrass
approximation theorem~\cite[p.~159, Theorem~7.26]{Rud76}
it is a uniform limit of polynomials in $\cos\theta$, hence of
finite cosine sums. Since the kernel in \eqref{poisson} has
mass one, \eqref{balayage} passes to the uniform limit for
all continuous data with a common limit at $+\infty$ and
$-\infty$.

Finally, let $u$ be bounded and continuous on $\R$. Multiplying
$u$ by continuous cutoffs that equal one on $[-N,N]$ and vanish
outside $[-N-1,N+1]$ gives a uniformly bounded sequence of
compactly supported functions converging pointwise to $u$.
Dominated convergence in \eqref{poisson} and
\eqref{balayage} completes the proof.
\end{proof}

\begin{proof}[Proof of Lemma~\ref{intervals}]
Take the intervals to be the images under $\chi$ of the
components of $\{Y>0\}$. As established in the construction
of $\chi$, the intervals are pairwise disjoint and form a
$T$-periodic family with exactly $m$ intervals per period.

Let $F$ be a continuous real-valued $2\pi$-periodic function
of mean $1/e$, and define $G$ and $L$ by \eqref{companion}
and \eqref{loss}, respectively. Since $T=2\pi n$, both $F$
and $G$ are $T$-periodic. The periodicity of the interval
family and the translation invariance of \eqref{poisson}
imply that $L$ is $T$-periodic. At every endpoint of $I$,
the harmonic extension $H_IF$ agrees with $F$. Thus the two
expressions in \eqref{loss} agree at the endpoints, even when
two intervals have a common endpoint. Consequently, $L$ is
continuous.

On each component $(x_-,x_+)$ of $\{Y>0\}$, the definition
\eqref{loss} and the identity \eqref{balayage} give
\[
 \int_{x_-}^{x_+}(G-L)(\chi(x))\dd x
 =\int_{x_-}^{x_+}H_IF(\chi(x))\dd x
 =\int_{x_-}^{x_+}F(Q(x))\dd x.
\]
On $\{Y=0\}$ we have $\chi=Q$ and $(G-L)(\chi(x))=F(Q(x))$.
Choose a period starting at an endpoint of a component of
$\{Y>0\}$. Each component in this period is then counted
in full. Summing and integrating over the complement gives
\begin{equation}\label{transfer}
 \int (G-L)(\chi(x))\dd x
 =\int F(Q(x))\dd x.
\end{equation}

Applying \eqref{two} to $L$, followed by \eqref{transfer}
and \eqref{two} applied to $G$, yields
\begin{align*}
 \int L(q)\dd q+\int L(Q(x))\dd x
 &=2\int L(\chi(x))\dd x\\
 &=2\int G(\chi(x))\dd x-2\int F(Q(x))\dd x\\
 &=\int G(q)\dd q+\int(G-2F)(Q(x))\dd x\\
 &=\int G(q)\dd q+\int\cos Q(x)\dd x.
\end{align*}
By \eqref{companion}, the mean of $G$ is $2/e$. Taking real
parts in \eqref{phase-average} at $y=0$ gives
$\int\cos Q(x)\dd x=T\Re a_n$. We conclude that
\[
 \int L(q)\dd q+\int L(Q(x))\dd x
 =T\left(\frac2e+\Re a_n\right),
\]
which is precisely \eqref{gap}.
\end{proof}

\section{The comparison function}\label{profile}

\subsection{Construction and Fourier coefficients}

We return to the case $m=n=1$ considered in
Section~\ref{overview}, with
\[
 Q(z)=z+\cot\frac z2.
\]
Since $Q'(x)<0$ for $0<|x|<\pi/2$ and $Q'(\pm\pi/2)=0$,
the raised arc above $(-\pi/2,\pi/2)$ maps under $Q$ onto
$(-R,R)$, where
\[
 R=Q(\pi/2)=1+\frac{\pi}{2}.
\]
For this example $a_1=-2/e$. As explained after
Lemma~\ref{all}, the left-hand side of \eqref{gap} vanishes.
To have $L\ge0$ we must therefore have
\[
 H_{(-R,R)}F=G\quad\text{on }(-R,R),
 \qquad
 F=G\quad\text{on }[R,2\pi-R].
\]

For each $q\in\R$, let $x$ be the unique real number satisfying
$q=\chi(x)$ and put $z=x+iY(x)$. We define
\begin{equation}\label{profiledef}
 F(q)=\frac1e\Im\sin z-\cos q.
\end{equation}
The symmetry $Q(-\bar z)=-\overline{Q(z)}$ implies that $Y$ is
even and $\chi$ is odd. Together with the periodicity of $Y$ and
the identity $\chi(x+2\pi)=\chi(x)+2\pi$, we conclude that $F$
and $G$ are even and $2\pi$-periodic. By \eqref{companion}
and \eqref{profiledef},
\begin{equation}\label{profile-difference}
 G(q)-F(q)=\frac1e\cos x\sinh Y(x)\ge0.
\end{equation}
Indeed, $Y(x)>0$ precisely when $|x|<\pi/2$ modulo $2\pi$.
Consequently, equality in \eqref{profile-difference} holds
outside the translates of $(-R,R)$ by multiples of $2\pi$.

All decimals appearing in the estimates are exact rational
numbers. For the numerical inequalities we use
$3.14<\pi<22/7$ and $2.718<e<2.72$.

\begin{lem}\label{fourier}
The function $F$ belongs to $C^1(\R)$, has mean $1/e$, and
admits the Fourier expansion
\begin{equation}\label{four}
 F(q)=\frac1e-\sum_{k\ge1}\sqrt{\pi k}\,c_k\cos(kq),
 \qquad
 c_1=\frac{1+e^{-2}}{2\sqrt\pi},
 \quad
 c_2=-\frac{2}{3e^3\sqrt{2\pi}}.
\end{equation}
Moreover,
\begin{equation}\label{sums}
 \sum_{k\ge2}|c_k|<0.029,\qquad
 \sum_{k\ge2}k|c_k|<0.10,\qquad
 \sum_{k\ge2}\sqrt{\pi k}\,|c_k|<0.10.
\end{equation}
\end{lem}

\begin{proof}
We first construct a holomorphic function on $\D$ whose
boundary real part is $F$.

The curve $\zeta=e^{ix-Y(x)}$, $0\le x\le2\pi$, is a Jordan
curve enclosing the origin. Since $Y(0)>0$, the point $1$ lies
outside the closed region bounded by the curve. The map
\[
 \zeta\longmapsto
 \zeta\exp\left(\frac{1+\zeta}{1-\zeta}\right)
\]
is therefore holomorphic in a neighborhood of the closed
region. On the boundary, its value is
\[
 e^{iQ(x+iY(x))}=e^{i\chi(x)}.
\]
Since $\chi$ is strictly increasing and
$\chi(x+2\pi)=\chi(x)+2\pi$, the image of the boundary traverses
$\T$ exactly once in the positive direction. The maximum
modulus principle puts the image of the interior in $\D$.
By the argument principle~\cite[p.~152, Theorem~18]{Ahl79},
each point of $\D$ has one preimage counted with multiplicity.
In particular, the derivative never vanishes in the interior,
and the map is conformal onto $\D$.

Denote the inverse map by $P$. Since $P(\D)$ is a bounded
Jordan domain, the Carath\'eodory extension theorem
\cite[p.~21, Theorem~2.4]{CF24} gives a homeomorphism of
$\overline{\D}$ onto $\overline{P(\D)}$. Conjugation commutes
with the forward map and hence with $P$, so the Taylor
coefficients of $P$ are real. From the inverse relation
\begin{equation}\label{inverse-relation}
 \eta=P(\eta)\exp\left(\frac{1+P(\eta)}{1-P(\eta)}\right)
\end{equation}
we obtain
\begin{equation}\label{inverse-expansion}
 P(\eta)=\sum_{k\ge1}p_k\eta^k
 =e^{-1}\eta-2e^{-2}\eta^2+O(\eta^3).
\end{equation}

Consider the function
\begin{equation}\label{analytic-profile}
 V(\eta)=\frac1{2e}
 \left(\frac1{P(\eta)}-P(\eta)\right)
 -\frac12\left(\eta+\frac1\eta\right).
\end{equation}
Since $P$ is univalent and $P(0)=0$, the only possible
singularity of $V$ in $\D$ is at the origin. By
\eqref{inverse-expansion},
\[
 \frac1{P(\eta)}=\frac e\eta+2+O(\eta),
\]
so the singularity is removable and $V(0)=1/e$.

For $q=\chi(x)$ and $z=x+iY(x)$, the boundary correspondence
gives $P(e^{iq})=e^{iz}$. Substituting into
\eqref{analytic-profile}, we find
\begin{equation}\label{boundary-profile}
 V(e^{iq})=-\frac{i}{e}\sin z-\cos q,
 \qquad
 \Re V(e^{iq})=F(q).
\end{equation}
The mean value formula~\cite[p.~134, (34)]{Ahl79}
on circles of radius tending to one gives
\[
 \frac1{2\pi}\int_0^{2\pi}F(q)\dd q
 =\Re V(0)=\frac1e.
\]

Differentiating \eqref{inverse-relation} yields
\[
 \eta P'(\eta)
 =\frac{P(\eta)(1-P(\eta))^2}{1+P(\eta)^2}.
\]
Using the derivative of $P$ in \eqref{analytic-profile},
we obtain
\begin{equation}\label{profile-derivative}
 V(\eta)+\eta V'(\eta)
 =\frac{1-P(\eta)}e-\eta.
\end{equation}
Since $P$ and $V$ extend continuously to $\T$,
\eqref{profile-derivative} shows that $V'$ also extends
continuously to $\T$. Letting $r\uparrow1$ in the identity
\[
 V(re^{ib})-V(re^{ia})=\int_a^b ire^{iq}V'(re^{iq})\dd q
\]
shows that $q\mapsto V(e^{iq})$ is continuously differentiable,
with derivative $ie^{iq}V'(e^{iq})$. In particular, $F\in C^1(\R)$.

Integrating \eqref{profile-derivative} term by term gives
\[
 V(\eta)=\frac1e-\frac{\eta}{2}
 -\frac1e\sum_{k\ge1}\frac{p_k}{k+1}\eta^k.
\]
For $0<r<1$, orthogonality and $|P|<1$ give
\[
 \sum_{k\ge1}p_k^2r^{2k}
 =\frac{1}{2\pi}\int_0^{2\pi}|P(re^{iq})|^2\dd q\le 1.
\]
Letting $r\uparrow1$ gives $\sum p_k^2\le1$. By Cauchy--Schwarz,
$\sum |p_k|/(k+1)<\infty$, so the series for $V$ converges
absolutely and uniformly on $\overline{\D}$.
Taking real parts on $\T$ and using \eqref{inverse-expansion}
and \eqref{boundary-profile}, we obtain \eqref{four}, with
\begin{equation}\label{fourier-coefficients}
 \sqrt{\pi k}\,c_k=\frac{p_k}{e(k+1)}
 \qquad(k\ge2).
\end{equation}

To prove \eqref{sums}, we estimate the area of $P(\D)$.
The identity
\begin{equation}\label{model-phase}
 Q(x+iy)
 =x+\frac{\sin x}{\cosh y-\cos x}
 +i\left(y-\frac{\sinh y}{\cosh y-\cos x}\right)
\end{equation}
shows that
\[
 \Im Q(x+i)<0
 \quad\Longleftrightarrow\quad
 \cos x>e^{-1}.
\]
Since $\cos(3\pi/8)>e^{-1}$, the
monotonicity in \eqref{phase-imaginary} gives $Y(x)>1$ for
$|x|\le3\pi/8$. The boundary of $P(\D)$ has polar radius
$e^{-Y(x)}$. On $|\eta|<r<1$, the change of variables by the
injective map $P$, whose Jacobian is $|P'|^2$~\cite[p.~76,
(6)]{Ahl79}, and orthogonality of the powers of $\eta$ give
\[
 \operatorname{area}(P(r\D))=\pi\sum_{k\ge1}k p_k^2 r^{2k}.
\]
Letting $r\uparrow1$ and computing the area in polar coordinates
give
\[
 \sum_{k\ge1}k p_k^2
 =\frac{\operatorname{area}(P(\D))}{\pi}
 =\frac1{2\pi}\int_{-\pi}^{\pi}e^{-2Y(x)}\dd x
 \le\frac{5+3e^{-2}}8.
\]
Subtracting the contributions of $p_1$ and $p_2$ in
\eqref{inverse-expansion} and using $e<2.72$, we obtain
\begin{equation}\label{area-tail}
 \sum_{k\ge3}k p_k^2
 \le\frac{5+3e^{-2}}8-e^{-2}-8e^{-4}
 <\frac25.
\end{equation}

By \eqref{fourier-coefficients}, \eqref{area-tail} and the
Cauchy--Schwarz inequality,
\begin{align}
 \sum_{k\ge3}|c_k|
 &\le\frac{\sqrt{2/5}}{e\sqrt\pi}
 \left(\sum_{k\ge3}\frac1{k^2(k+1)^2}\right)^{1/2},
 \label{tail-unweighted}\\
 \sum_{k\ge3}k|c_k|
 &\le\frac{\sqrt{2/5}}{e\sqrt\pi}
 \left(\sum_{k\ge3}\frac1{(k+1)^2}\right)^{1/2}.
 \label{tail-weighted}
\end{align}
The elementary inequalities
\[
 \frac3{k^2(k+1)^2}
 \le\frac1{k^3}-\frac1{(k+1)^3},
 \qquad
 \frac1{(k+1)^2}
 <\frac1{k+1/2}-\frac1{k+3/2}
\]
give, upon summation,
\[
 \sum_{k\ge3}\frac1{k^2(k+1)^2}\le\frac1{81},
 \qquad
 \sum_{k\ge3}\frac1{(k+1)^2}<\frac27.
\]
Substitution into \eqref{tail-unweighted} and
\eqref{tail-weighted} yields
\begin{equation}\label{fourier-tail}
 \sum_{k\ge3}|c_k|<0.015,\qquad
 \sum_{k\ge3}k|c_k|<0.072.
\end{equation}
Since $|c_2|<0.014$ by \eqref{four}, we conclude that
\[
 \sum_{k\ge2}|c_k|<0.029,\qquad
 \sum_{k\ge2}k|c_k|<0.10.
\]
A further application of the Cauchy--Schwarz inequality gives
\[
 \sum_{k\ge2}\sqrt{\pi k}\,|c_k|
 \le
 \left(\pi\sum_{k\ge2}|c_k|
           \sum_{k\ge2}k|c_k|\right)^{1/2}
 <\sqrt{0.029\cdot0.10\pi}<0.10.
\]
This completes the proof of \eqref{sums}.
\end{proof}

\subsection{Comparison on a single interval}

We first establish \eqref{compare-all} for intervals that meet
at most one translate of $(-R,R)$ by a multiple of $2\pi$.
By periodicity, it suffices to consider intervals contained in
$(R-2\pi,2\pi-R)$.

\begin{lem}\label{single}
Let $I$ be an open interval contained in $(R-2\pi,2\pi-R)$.
Then
\begin{equation}\label{single-comparison}
 H_IF(q)\le G(q)\qquad(q\in I),
\end{equation}
with equality throughout $I$ when $I=(-R,R)$.

Moreover, if $0<x\le2\pi-R$ and $R\le t\le2\pi-R$, then
\begin{equation}\label{endpoint-comparison}
 H_{(-x,t)}F(q)\le H_{(-x,R)}F(q)
 \qquad(-x<q<R).
\end{equation}
\end{lem}

\begin{proof}
Let $Z$ be the inverse of $Q$ mapping the upper half-plane
conformally onto the region
\[
 -\frac{\pi}{2}<x<\frac{\pi}{2},
 \qquad -Y(x)<y<0
\]
constructed in Section~\ref{phase}. Its boundary is a Jordan
curve. Composing $Z$ with a conformal map of $\D$ onto the
upper half-plane, we may apply the Carath\'eodory extension
theorem~\cite[p.~21, Theorem~2.4]{CF24}. The boundary correspondence
proved for \eqref{lower-region} and illustrated in
Figure~\ref{fig:phase} then gives
\begin{equation}\label{inverse-boundary}
 \begin{cases}
 Z(q)=\bar z,\quad z=x+iY(x),\quad q=\chi(x),
     & |q|<R,\\
 Z(q)\in(-\pi/2,\pi/2),& |q|>R.
 \end{cases}
\end{equation}

With $V$ defined by \eqref{analytic-profile}, consider the
bounded holomorphic function
\begin{equation}\label{comparison-holomorphic}
 J(w)=V(e^{iw})+\frac{i}{e}\sin Z(w),
 \qquad \Im w>0.
\end{equation}
For $|q|<R$, equations \eqref{boundary-profile} and
\eqref{inverse-boundary} give
\[
 J(q)
 =-\frac{i}{e}\sin z-\cos q+\frac{i}{e}\sin\bar z
 =\frac2e\Im\sin z-\cos q
 =G(q).
\]
For $|q|>R$, the value $Z(q)$ is real, so
$\Re J(q)=\Re V(e^{iq})=F(q)$. Thus
\begin{equation}\label{comparison-boundary}
 \Re J(q)=
 \begin{cases}
 G(q),&|q|\le R,\\
 F(q),&|q|\ge R.
 \end{cases}
\end{equation}
The two expressions agree at $\pm R$ by
\eqref{profile-difference}.

We next compute the normal derivative of $\Re J$ on the real
axis. Since
\[
 Q'(z)=\frac{\cos z}{\cos z-1},
\]
the inverse relation $Q(Z(w))=w$ gives
\begin{equation}\label{inverse-derivative}
 \frac{d}{dw}\sin Z(w)=\cos Z(w)-1.
\end{equation}
Although $Q'$ vanishes at $\pm\pi/2$, the right-hand side of
\eqref{inverse-derivative} extends continuously to the real
axis, including $\pm R$. Integrating along horizontal or
vertical line segments and passing to the boundary shows that
the extension gives the tangential derivative of $\sin Z$
and, after multiplication by $i$, its inward normal derivative.

On the other hand, \eqref{profile-derivative} and
\eqref{boundary-profile} give
\begin{equation}\label{boundary-derivative}
 \frac{d}{dq}V(e^{iq})
 =\sin q+\frac{i}{e}(1-\cos z),
 \qquad z=x+iY(x),\quad q=\chi(x).
\end{equation}
Combining \eqref{comparison-holomorphic},
\eqref{inverse-derivative} and \eqref{boundary-derivative},
we obtain
\[
 J'(q)=\sin q+\frac{i}{e}\bigl(\cos Z(q)-\cos z\bigr).
\]

For $|q|<R$ we have $\cos Z(q)=\overline{\cos z}$, so
$J'(q)$ is real. By continuity this also holds at $\pm R$.
For $R<|q|<2\pi-R$, we have $Y(x)=0$ and $\cos x\le0$,
whereas $\cos Z(q)\ge0$ by \eqref{inverse-boundary}.
The Cauchy--Riemann equations give
\begin{equation}\label{normal-derivative}
 -\partial_y\Re J(q+i0)
 =\Im J'(q)
 =
 \begin{cases}
 0,&|q|\le R,\\[2pt]
 \displaystyle\frac{\cos Z(q)-\cos x}{e}\ge0,
     &R<|q|<2\pi-R.
 \end{cases}
\end{equation}

We use the following elementary consequence of the Poisson
formula. Let $u$ be a bounded harmonic function in the upper
half-plane, continuous up to the real axis. If the inward
normal derivative exists at every point of a bounded open
interval $I$, then
\begin{equation}\label{boundary-principle}
 \left.
 \begin{aligned}
 u(q)&\le0 &&(q\in\R\setminus I),\\
 \partial_yu(q+i0)&\ge0 &&(q\in I)
 \end{aligned}
 \right\}
 \quad\Longrightarrow\quad u\le0.
\end{equation}
Indeed, by the Poisson representation
\cite[p.~148, Theorem~7.5]{ABR01}, a positive value of $u$
in the upper half-plane would force a positive boundary value.
The maximum on $\overline I$ would then be attained at some
$q_0\in I$, since $u\le0$ on $\R\setminus I$. Subtracting the
Poisson formula for $u$ from that for the constant $u(q_0)$
gives
\[
 \frac{u(q_0)-u(q_0+iy)}{y}
 \ge\frac{u(q_0)}{\pi}
 \int_{\R\setminus I}\frac{\dd t}{(t-q_0)^2+y^2}.
\]
As $y\downarrow0$, the integral has a strictly positive finite
limit. The left-hand side tends to $-\partial_yu(q_0+i0)$,
contradicting the derivative condition.

We apply \eqref{boundary-principle} to $H_IF-\Re J$.
On $\R\setminus I$, the boundary values of $H_IF$ equal $F$,
and \eqref{comparison-boundary} gives $\Re J\ge F$.
On $I$, symmetry across the real axis gives
$\partial_yH_IF(q+i0)=0$. Hence \eqref{normal-derivative}
implies
\[
 \partial_y(H_IF-\Re J)(q+i0)\ge0
 \qquad(q\in I).
\]
By \eqref{boundary-principle}, we have $H_IF\le\Re J$.
Since $F=G$ for $R\le|q|\le2\pi-R$,
\eqref{comparison-boundary} yields \eqref{single-comparison}.

When $I=(-R,R)$, the boundary values of $H_IF$ and $\Re J$
agree on $\R\setminus I$, and their normal derivatives vanish
on $I$ by \eqref{normal-derivative}. Applying
\eqref{boundary-principle} to $\Re J-H_IF$ gives the reverse
inequality. Thus $H_{(-R,R)}F=G$ on $(-R,R)$.

Finally, suppose that $0<x\le2\pi-R$ and $R\le t\le2\pi-R$.
By \eqref{single-comparison} and \eqref{profile-difference},
\[
 H_{(-x,t)}F(q)\le G(q)=F(q)
 \qquad(R\le q\le t).
\]
Outside $(-x,t)$, both $H_{(-x,t)}F$ and $H_{(-x,R)}F$
have boundary values $F$. Consequently,
\[
 H_{(-x,t)}F-H_{(-x,R)}F\le0
 \quad\text{on }\R\setminus(-x,R).
\]
The normal derivative of the difference vanishes on $(-x,R)$
by symmetry. Applying \eqref{boundary-principle} with
$I=(-x,R)$ proves \eqref{endpoint-comparison}.
\end{proof}

\subsection{The minimum of the comparison function}

\begin{lem}\label{minimum}
The function $G$ is strictly increasing on $[0,\pi]$ and
satisfies
\[
 \min_{q\in\R}G(q)=G(0)>\frac58.
\]
\end{lem}

\begin{proof}
On $[R,\pi]$, equation \eqref{profile-difference} gives
$G(q)=-\cos q$, so it remains to consider $0<q<R$.

Write $q=Q(x+iy)$, where $0<x<\pi/2$ and $y=Y(x)>0$,
and put $t=q-x$. Taking real and imaginary parts in
\eqref{model-phase}, we obtain
\begin{equation}\label{model-coordinates}
 \cos x=\cosh y-\frac{\sinh y}{y},
 \qquad
 t=\frac{y\sin x}{\sinh y}.
\end{equation}
The function
\[
 \cosh y-\frac{\sinh y}{y}
 =\sum_{k\ge1}\frac{2k}{(2k+1)!}y^{2k}
\]
is strictly increasing for $y>0$. Hence $y\le y_0=Y(0)$,
where $y_0$ is the unique positive solution of
\begin{equation}\label{central-height}
 y_0\tanh\frac{y_0}{2}=1.
\end{equation}

We first estimate $G(0)$. The exponential series gives
\[
 4.65<e^{1.54}<4.70.
\]
For the lower bound, it suffices to retain the terms through
degree six. For the upper bound, the remaining tail is at most
\[
 \frac{(1.54)^7}{7!}\frac1{1-1.54/8}.
\]
Since
\[
 1.54\tanh\frac{1.54}{2}
 <1.54\,\frac{4.70-1}{4.70+1}<1,
\]
equation \eqref{central-height} implies that $y_0>1.54$.
Using \eqref{profiledef}, we conclude that
\begin{equation}\label{central-value}
 G(0)=\frac2e\sinh y_0-1
 >\frac{4.65-1/4.65}{2.72}-1
 >\frac58.
\end{equation}

We next prove that $G'(q)>0$ for $0<q<R$.
From \eqref{model-coordinates} we have
\begin{equation}\label{model-tangent}
 t\cot x=y\coth y-1,
 \qquad
 t^2=1+2t\cot x-y^2.
\end{equation}
Indeed, the second identity follows by substituting the first
into
\[
 t^2+(t\cot x)^2=\frac{y^2}{\sinh^2y}.
\]

For $y>0$, we have
\[
 0\le y\coth y-1\le\frac{y^2}{3}.
\]
The lower bound follows from $\tanh y\le y$. To prove the
upper bound, observe that
\[
 \frac{d}{dy}\bigl((3+y^2)\sinh y-3y\cosh y\bigr)
 =y(y\cosh y-\sinh y)\ge0.
\]
Since the expression being differentiated vanishes at zero,
the upper bound follows. Combining with
\eqref{model-tangent}, we obtain
\begin{equation}\label{model-t-bounds}
 0\le t\cot x\le\frac{y^2}{3},
 \qquad
 0<t^2\le1-\frac{y^2}{3}.
\end{equation}

Taking real parts in \eqref{boundary-derivative} and recalling
that $G(q)=2F(q)+\cos q$, we find
\[
 G'(q)=\sin q-\frac2e\sin x\sinh y.
\]
Since $q=x+t$, division by $\sin x>0$ gives
\begin{equation}\label{G-derivative}
 \frac{G'(q)}{\sin x}
 =\cos t+\cot x\sin t-\frac2e\sinh y.
\end{equation}
Using $\cos t\ge1-t^2/2$, $\sin t\ge t-t^3/6$ and
\eqref{model-tangent}, we obtain
\begin{align*}
 \cos t+\cot x\sin t
 &\ge1-\frac{t^2}{2}+t\cot x-\frac{t^3\cot x}{6}\\
 &=\frac{1+y^2}{2}-\frac{t^3\cot x}{6}.
\end{align*}
By \eqref{model-t-bounds},
\[
 t^3\cot x
 =t^2(t\cot x)
 \le\left(1-\frac{y^2}{3}\right)\frac{y^2}{3}.
\]
Substituting into \eqref{G-derivative} yields
\begin{equation}\label{G-derivative-bound}
 \frac{G'(q)}{\sin x}
 \ge\frac12+\frac49y^2+\frac{y^4}{54}
     -\frac2e\sinh y.
\end{equation}

The right-hand side of \eqref{G-derivative-bound} is strictly
decreasing in $y>0$. Retaining the terms through degree four
in the series for $\cosh y$ and bounding each pair by twice
its geometric mean gives
\[
 \cosh y
 \ge\left(1+\frac{2y^2}{5}\right)
   +\left(\frac{y^2}{10}+\frac{y^4}{24}\right)
 \ge 2\sqrt{\frac25}\,y+\frac{2}{\sqrt{240}}y^3
 \ge\frac54y+\frac18y^3.
\]
Consequently,
\[
 \frac89y+\frac2{27}y^3-\frac2e\cosh y
 \le\left(\frac89-\frac5{2e}\right)y
   +\left(\frac2{27}-\frac1{4e}\right)y^3<0.
\]

Since $y\le y_0$, it suffices to establish positivity in
\eqref{G-derivative-bound} at $y=y_0$.
By \eqref{central-height} and $y_0>1.54$,
\[
 \sinh y_0=\frac{2y_0}{y_0^2-1}
 <\frac{2(1.54)}{(1.54)^2-1}<2.25.
\]
It follows that
\[
 \frac12+\frac49y_0^2+\frac{y_0^4}{54}
 >\frac12+\frac49(1.54)^2+\frac{(1.54)^4}{54}
 >\frac{4.5}{2.718}
 >\frac2e\sinh y_0.
\]
Thus \eqref{G-derivative-bound} gives $G'(q)>0$ for $0<q<R$.

We have proved that $G$ is strictly increasing on $[0,\pi]$.
Evenness and $2\pi$-periodicity now imply that $G$ attains its
minimum at zero. The desired lower bound follows from
\eqref{central-value}.
\end{proof}

\section{Comparison on an arbitrary interval}\label{comparison}

We now complete the proof of Lemma~\ref{all}. For points at
distance at least $\pi$ from both endpoints, we prove
\eqref{compare-interior} by estimating the Poisson integral
directly. Near an endpoint we use the dependence of the Poisson
integral on the opposite endpoint to reduce \eqref{compare-all}
to Lemma~\ref{single}.

\subsection{The Poisson integral on the exterior rays}

Write $I=(-x,t)$ and fix $q\in I$. Denote the distances from
$q$ to the left and right endpoints by $u$ and $v$, respectively,
and the length of $I$ by $s$. Thus
\begin{equation}\label{endpoint-distances}
 u=q+x,\qquad v=t-q,\qquad s=u+v=x+t.
\end{equation}
The parameters $x$ and $t$ may have either sign, subject to
$x+t>0$. By writing the left endpoint as $-x$ we can use the
evenness of $F$ to treat both exterior rays with one integral,
\begin{equation}\label{rayB}
 B(x,r)=\frac1\pi\int_0^\infty
 \frac{e^{-1}-F(x+y)}{\sqrt y\,(1+ry)^{3/2}}\dd y,
 \qquad r\ge0.
\end{equation}
For $r>0$ the integral converges absolutely. At $r=0$ we
use cancellation. The periodic function $F-e^{-1}$ has mean
zero and hence has a bounded periodic primitive $P_0$.
The weight $y^{-1/2}(1+ry)^{-3/2}$ decreases to zero.
Integration by parts on $[A,M]$, $0<A<M$, with the primitive
$P_0(x+y)$ bounds the absolute value of the tail integral in
\eqref{rayB} by $2\|P_0\|_\infty/(\pi\sqrt A)$, uniformly in
$x$ and $r\ge0$. On $[0,A]$ a constant times $y^{-1/2}$ is an
integrable majorant. Thus $B$ is continuous also at $r=0$.

\begin{lem}\label{rays}
For $I=(-x,t)$ and $q\in I$, we have
\begin{equation}\label{ray-average}
 \begin{aligned}
 H_IF(q)-\frac1e
 ={}&-\sqrt{\frac{v}{su}}\int_0^1
 B\left(x,\frac{1-a^2}{u}+\frac{a^2}{s}\right)\dd a\\
 &-\sqrt{\frac{u}{sv}}\int_0^1
 B\left(t,\frac{1-a^2}{v}+\frac{a^2}{s}\right)\dd a.
 \end{aligned}
\end{equation}
\end{lem}

\begin{proof}
Since the Poisson kernel in \eqref{poisson} has integral one,
we may replace $F$ by $F-e^{-1}$ when computing
$H_IF(q)-e^{-1}$. On the left ray, substitute $-x-y$ for the
variable of integration and use the evenness of $F$. The
contribution from the left ray becomes
\[
 -\frac1\pi\sqrt{\frac{v}{su}}
 \int_0^\infty
 \frac{e^{-1}-F(x+y)}
 {\sqrt y\,(1+y/u)\sqrt{1+y/s}}\dd y.
\]
For $y\ge0$, direct integration gives
\begin{equation}\label{kernel-average}
 \frac1{(1+y/u)\sqrt{1+y/s}}
 =
 \int_0^1
 \left(1+y\left(\frac{1-a^2}{u}+\frac{a^2}{s}\right)\right)^{-3/2}
 \dd a.
\end{equation}
Indeed, an antiderivative of the integrand in
\eqref{kernel-average} is
\[
 \frac{a}{1+y/u}
 \left(1+y\left(\frac{1-a^2}{u}+\frac{a^2}{s}\right)\right)^{-1/2}.
\]
Substituting \eqref{kernel-average} into the integral over
the left ray and applying Fubini's theorem
\cite[p.~67, Theorem~2.37]{Fol99} gives the first term in
\eqref{ray-average}. Absolute convergence follows
from the boundedness of $F$ and the inequality
$(1-a^2)/u+a^2/s\ge1/s$.

The substitution $t+y$ on the right ray gives the second
term in \eqref{ray-average}.
\end{proof}

\subsection{Estimates for the integral $B$}

We shall use the Fourier expansion of $F$ to estimate $B$.
The gamma integral, the recurrence
$\Gamma(a+1)=a\Gamma(a)$ and $\Gamma(1/2)=\sqrt\pi$
\cite[Definition~8.17 and Theorem~8.18, p.~192, and
(99), p.~194]{Rud76} give, for $r>0$,
\[
 (1+ry)^{-3/2}
 =\frac2{\sqrt\pi}\int_0^\infty
 z^{1/2}e^{-z}e^{-ryz}\dd z.
\]
Substituting into \eqref{rayB}, using \eqref{four} and
evaluating the integral in $y$, we obtain
\begin{equation}\label{rayFourier}
 B(x,r)=\frac2{\sqrt\pi}\sum_{k\ge1}c_k
 \int_0^\infty z^{1/2}e^{-z}
 \Re\left(\frac{e^{ikx}}{\sqrt{rz/k-i}}\right)\dd z.
\end{equation}
Here the square root is chosen to have positive real part.
The calculation uses
\[
 \int_0^\infty y^{-1/2}e^{-(rz-ik)y}\dd y
 =\frac{\sqrt\pi}{\sqrt{rz-ik}}.
\]
For real $\lambda>0$, substitution of $t=\lambda y$ gives
the stated Laplace integral with $\lambda$ in place of
$rz-ik$. On compact subsets of $\Re\lambda>0$ the integrand
and its $\lambda$-derivative are bounded in modulus by
$(y^{-1/2}+y^{1/2})e^{-\delta y}$ for some $\delta>0$.
Thus both sides are holomorphic there, and the identity
theorem~\cite[Ch.~4, \S3.2, p.~127]{Ahl79} gives the formula
at $\lambda=rz-ik$ for $z>0$. To justify the interchanges
in \eqref{rayFourier}, first sum the absolute values using
$\sum_{k\ge1}\sqrt{\pi k}|c_k|<\infty$ from \eqref{sums}.
Integration in $z$ leaves a constant times
$y^{-1/2}(1+ry)^{-3/2}$, integrable for $r>0$.
Fubini's theorem~\cite[p.~67, Theorem~2.37]{Fol99} applies.

By the uniform tail bound for \eqref{rayB}, $B(x,r)\to B(x,0)$
as $r\downarrow0$. On the right-hand side of \eqref{rayFourier},
\[
 \left|(rz/k-i)^{-1/2}\right|\le1,
 \qquad
 \frac2{\sqrt\pi}\int_0^\infty z^{1/2}e^{-z}\dd z=1.
\]
Thus dominated convergence extends \eqref{rayFourier}
to $r=0$.

\begin{lem}\label{B-estimates}
For every $x\in\R$ and $r\ge0$,
\begin{equation}\label{B-uniform}
 |B(x,r)|<0.35.
\end{equation}
Moreover,
\begin{equation}\label{quadrant}
 B(x,r)>-0.29
 \qquad\text{if }x\notin(\pi/2,\pi)\pmod{2\pi},
\end{equation}
and
\begin{equation}\label{corner}
 B(R,r)<-0.28
 \qquad\text{for }0\le r\le\frac14.
\end{equation}
\end{lem}

\begin{proof}
Substituting $2.718<e<2.72$ and $3.14<\pi<22/7$ into
\eqref{four} and using \eqref{sums}, we have
\begin{equation}\label{first-harmonic}
 0.32<c_1<0.321,\qquad
 \sum_{k\ge2}|c_k|<0.029.
\end{equation}
Taking absolute values in \eqref{rayFourier} gives
\[
 |B(x,r)|\le c_1+\sum_{k\ge2}|c_k|
 <0.321+0.029=0.35,
\]
which proves \eqref{B-uniform}.

To prove \eqref{quadrant}, observe that for every $h\ge0$
we may write
\begin{equation}\label{angular-form}
 (h-i)^{-1/2}=\sqrt{\sin(2\alpha)}\,e^{i\alpha},
 \qquad 0\le\alpha\le\frac{\pi}{4}.
\end{equation}
The inequality $\cos(x+\alpha)<-\cos\alpha$ requires
$x\in(\pi-2\alpha,\pi)$ modulo $2\pi$. This interval is
contained in $(\pi/2,\pi)$. Thus for $x$ outside
$(\pi/2,\pi)$ modulo $2\pi$,
\[
 \cos(x+\alpha)\ge-\cos\alpha
 \qquad\left(0\le\alpha\le\frac{\pi}{4}\right).
\]
Also,
\[
 \max_{0\le\alpha\le\pi/4}
 \sqrt{\sin(2\alpha)}\cos\alpha
 =\sqrt{\frac{3\sqrt3}{8}},
\]
since $2\sin\alpha\cos^3\alpha$ is maximal at $\alpha=\pi/6$.
Applying \eqref{angular-form} to the term $k=1$ in
\eqref{rayFourier} and using \eqref{first-harmonic} for
the remaining terms, we obtain
\[
 B(x,r)
 \ge-0.321\sqrt{\frac{3\sqrt3}{8}}-0.029
 >-0.29.
\]

It remains to prove \eqref{corner}. Recall that
$R=1+\pi/2$ and put $\delta=1-\pi/4$, so that
$R+\pi/4=\pi+\delta$. The contribution of the first harmonic
in \eqref{rayFourier} at $x=R$ is
\begin{equation}\label{corner-first}
 -\frac{2c_1}{\sqrt\pi}\int_0^\infty
 z^{1/2}e^{-z}
 \Re\left(\frac{e^{i\delta}}{\sqrt{1+irz}}\right)\dd z.
\end{equation}
The contribution of the second harmonic is nonpositive.
Indeed, $c_2<0$ by \eqref{four}, while
\[
 [2R,2R+\pi/4]\subset(3\pi/2,2\pi),
\]
so the real part in \eqref{rayFourier} is positive for $k=2$.
By \eqref{fourier-tail}, the absolute value of the contribution
from all $k\ge3$ is less than $0.015$.

For $h\ge0$, integrating the second derivative of
$(1+ih)^{-1/2}$ twice gives
\[
 \left|(1+ih)^{-1/2}-1+\frac{ih}{2}\right|
 \le\int_0^h (h-t)\,\frac34|1+it|^{-5/2}\dd t
 \le\frac38h^2.
\]
Consequently,
\[
 \Re\left(\frac{e^{i\delta}}{\sqrt{1+ih}}\right)
 \ge\cos\delta+\frac h2\sin\delta-\frac38h^2.
\]
Substituting $h=rz$ and using
\[
 \frac2{\sqrt\pi}\int_0^\infty z^{3/2}e^{-z}\dd z
 =\frac32,\qquad
 \frac2{\sqrt\pi}\int_0^\infty z^{5/2}e^{-z}\dd z
 =\frac{15}{4},
\]
we obtain
\begin{equation}\label{corner-taylor}
 \begin{aligned}
 \frac2{\sqrt\pi}\int_0^\infty z^{1/2}e^{-z}
 \Re\left(\frac{e^{i\delta}}{\sqrt{1+irz}}\right)\dd z
 \ge \cos\delta+\frac34r\sin\delta-\frac{45}{32}r^2.
 \end{aligned}
\end{equation}
The quadratic in \eqref{corner-taylor} is concave in $r$.
The bounds $3/14<\delta<0.215$ give
$\cos\delta\ge1-\delta^2/2>0.976$ and
$\sin\delta\ge\delta-\delta^3/6>0.21$. Hence the minimum
of the quadratic on $[0,1/4]$ is greater than
\[
 \min\left\{0.976,\,
 0.976+\frac3{16}(0.21)-\frac{45}{512}\right\}>0.925.
\]
Combining \eqref{corner-first}, \eqref{corner-taylor} and
the bound for the harmonics with $k\ge3$, we conclude that
\[
 B(R,r)<-0.32(0.925)+0.015<-0.28
 \qquad(0\le r\le1/4).
\]
\end{proof}

We can now establish the required estimate away from the
endpoints of $I$.

\begin{lem}\label{interior-comparison}
If $q\in I$ is at distance at least $\pi$ from both endpoints,
then
\begin{equation}\label{middle}
 H_IF(q)<\frac58.
\end{equation}
\end{lem}

\begin{proof}
In the notation of \eqref{endpoint-distances}, the hypothesis
is $u,v\ge\pi$. In particular, $s\ge2\pi$.

Suppose first that $s\ge3\pi$. By \eqref{ray-average}
and \eqref{B-uniform},
\begin{align*}
 H_IF(q)
 &\le\frac1e+0.35
 \left(\sqrt{\frac{v}{su}}+\sqrt{\frac{u}{sv}}\right)\\
 &=\frac1e+0.35\sqrt{\frac1u+\frac1v}.
\end{align*}
Since $u+v=s$ and $u,v\ge\pi$, we have
$uv\ge\pi(s-\pi)$. Hence
\[
 H_IF(q)
 \le\frac1e+0.35\sqrt{\frac1\pi+\frac1{s-\pi}}
 \le\frac1e+0.35\sqrt{\frac3{2\pi}}
 <\frac58.
\]

Suppose next that $2\pi\le s\le3\pi$. The angles $x$ and $t$
cannot both belong to $(\pi/2,\pi)$ modulo $2\pi$, since
otherwise their sum would belong to $(\pi,2\pi)$ modulo
$2\pi$, contrary to $x+t=s\in[2\pi,3\pi]$.

We may therefore use \eqref{quadrant} on one ray and
\eqref{B-uniform} on the other. By the Cauchy--Schwarz
inequality and \eqref{ray-average},
\[
 H_IF(q)
 \le\frac1e+
 \sqrt{0.29^2+0.35^2}
 \sqrt{\frac{v}{su}+\frac{u}{sv}}.
\]
The assumptions $u,v\ge\pi$ give
\[
 \frac{v}{su}+\frac{u}{sv}
 \le\frac{v}{s\pi}+\frac{u}{s\pi}
 =\frac1\pi.
\]
Consequently,
\[
 H_IF(q)
 \le\frac1e+\sqrt{\frac{0.29^2+0.35^2}{\pi}}
 <0.368+0.257=\frac58.
\]
\end{proof}

\subsection{Variation of the endpoints}

The next step is to determine how $H_IF(q)$ changes when
one endpoint of $I$ moves and $q$ remains fixed. For
$I=(-x,t)$, define
\begin{equation}\label{D-definition}
 D(x,t)=\frac{\sqrt{s}}{2\pi}
 \int_{\R\setminus I}
 \frac{F(y)-F(-x)}
 {|y+x|\sqrt{(y+x)(y-t)}}\dd y.
\end{equation}
Since $F$ is bounded and continuously differentiable,
the integral in \eqref{D-definition} converges absolutely.
As \eqref{slide} shows, the sign of $D(x,t)$ determines
whether increasing $x$ raises or lowers $H_IF(q)$, independently
of the point $q\in I$.

\begin{lem}\label{endpoint-variation}
For $q\in I=(-x,t)$, we have
\begin{subequations}\label{slide}
\begin{align}
 \partial_x H_IF(q)
 &=\sqrt{\frac{v}{su}}\,D(x,t),
 \label{slide-left}\\
 \partial_t H_IF(q)
 &=\sqrt{\frac{u}{sv}}\,D(t,x),
 \label{slide-right}\\
 \partial_tD(x,t)
 &=\frac{D(t,x)}{2s}.
 \label{slide-D}
\end{align}
\end{subequations}
Moreover,
\begin{equation}\label{tip}
 \lim_{q\downarrow-x}
 \frac{H_IF(q)-F(q)}{\sqrt{q+x}}
 =2D(x,t),
\end{equation}
and
\begin{equation}\label{split}
 D(x,t)
 =-B_x(x,0)+\frac14\int_0^{1/s}B(x,r)\dd r
 -\frac1{2s}B(t,1/s),
\end{equation}
where $B_x$ denotes differentiation with respect to the
first variable.
\end{lem}

\begin{proof}
We first prove \eqref{slide-left}. Since the Poisson kernel
has integral one, \eqref{poisson} gives
\begin{equation}\label{poisson-subtracted}
 H_IF(q)-F(-x)
 =\frac{\sqrt{uv}}{\pi}
 \int_{\R\setminus I}
 \frac{F(y)-F(-x)}
 {|y-q|\sqrt{(y+x)(y-t)}}\dd y.
\end{equation}
Fix $q<t$ and let $x$ vary in a compact subinterval of
$(-q,\infty)$. Then $u$ and $s$ are bounded away from zero.
On the left ray, $|F(y)-F(-x)|\le\|F'\|_\infty|y+x|$.
Thus the integrand in \eqref{poisson-subtracted} is
$O(|y+x|^{1/2})$ near $-x$ and its partial derivative at
fixed $y$ is $O(|y+x|^{-1/2})$, uniformly in $x$.

Truncate the left ray at $-x-1/j$. Differentiation gives
a boundary term of order $O(j^{-1/2})$. The integral of
the derivative over the omitted segment is also $O(j^{-1/2})$.
At the fixed endpoint $t$ the derivative is $O((y-t)^{-1/2})$,
and at infinity it is $O(|y|^{-2})$. The truncated integrals
converge pointwise and their derivatives converge uniformly.
We may therefore differentiate the limit by
\cite[p.~152, Theorem~7.17]{Rud76}.

The derivative of $-F(-x)$ on the left cancels its contribution
on the right because the Poisson kernel has mass one. For
$y\in\R\setminus\overline I$, we have
\[
 \frac{\partial}{\partial x}
 \frac{\sqrt{uv}}
 {|y-q|\sqrt{(y+x)(y-t)}}
 =
 \frac12\sqrt{\frac vu}\,
 \frac1{|y+x|\sqrt{(y+x)(y-t)}}.
\]
Substitution into \eqref{poisson-subtracted} gives
\eqref{slide-left}. Reflection about the origin and the
evenness of $F$ give \eqref{slide-right}.

For \eqref{tip}, put $h=q+x$ and take $0<h<s/2$. Measure
distance $y>0$ from the finite endpoint of each exterior ray.
By \eqref{poisson-subtracted} and evenness of $F$,
\[
 \frac{H_IF(q)-F(-x)}{\sqrt h}
 =\frac{\sqrt{s-h}}{\pi}\int_0^\infty
 \left(\frac{F(x+y)-F(x)}{y+h}
      +\frac{F(t+y)-F(x)}{s+y-h}\right)
 \frac{\dd y}{\sqrt{y(s+y)}}.
\]
On a compact subset of $\{(x,t):x+t>0\}$, the first numerator
is at most $\|F'\|_\infty y$ in modulus and $s+y-h\ge s/2+y$.
Both numerators are also bounded by $2\|F\|_\infty$.
Thus the integrand is bounded by
$C\min\{y^{-1/2},y^{-2}\}$ uniformly in $x,t,h$.
On compact subintervals of $0<y<\infty$ convergence as
$h\downarrow0$ is uniform in the endpoints. The integrable
bound controls both tails, so the limit is locally uniform in
$(x,t)$. Setting $h=0$ on the right gives $2D(x,t)$ by
\eqref{D-definition} and also proves continuity of $D$.
Since $|F(q)-F(-x)|\le\|F'\|_\infty h$, this proves
\eqref{tip} with the same local uniformity.

To prove \eqref{slide-D}, fix $-x<t_1<t_2$ and integrate
\eqref{slide-right} with respect to the right endpoint.
For $-x<q<t_1$, we obtain
\[
 \frac{H_{(-x,t_2)}F(q)-H_{(-x,t_1)}F(q)}
 {\sqrt{q+x}}
 =
 \int_{t_1}^{t_2}
 \frac{D(b,x)}{\sqrt{(x+b)(b-q)}}\dd b.
\]
For $0<q+x<(x+t_1)/2$ we have $b-q\ge(x+t_1)/2$
throughout $[t_1,t_2]$. Thus the integrand converges uniformly
as $q\downarrow-x$. Applying \eqref{tip} on the left gives
\[
 2D(x,t_2)-2D(x,t_1)
 =\int_{t_1}^{t_2}\frac{D(b,x)}{x+b}\dd b.
\]
The continuity of $D$ now yields \eqref{slide-D} by the
fundamental theorem of calculus.

It remains to prove \eqref{split}. At $r=0$, first truncate
\eqref{rayB} at $y=A$. On $(0,A)$ the differentiated integrand
is bounded in modulus by $\|F'\|_\infty/(\pi\sqrt y)$.
Integration by parts with the bounded primitive $F(x+y)$
bounds the differentiated tail by
$2\|F\|_\infty/(\pi\sqrt A)$, uniformly in $x$.
Hence \cite[Theorem~7.17, p.~152]{Rud76} permits passage
to the limit in the derivatives. Integration by parts gives
\begin{equation}\label{B-derivative}
 -B_x(x,0)
 =\frac1\pi\int_0^\infty\frac{F'(x+y)}{\sqrt y}\dd y
 =\frac1{2\pi}\int_0^\infty
       \frac{F(x+y)-F(x)}{y^{3/2}}\dd y.
\end{equation}
The boundary terms vanish because $F$ is bounded and
$F(x+y)-F(x)=O(y)$ as $y\downarrow0$.

Splitting the integral in \eqref{D-definition} into its two
exterior rays and using the evenness of $F$, we obtain
\begin{equation}\label{D-rays}
 D(x,t)
 =\frac1{2\pi}\int_0^\infty
 \frac{F(x+y)-F(x)}
 {y^{3/2}\sqrt{1+y/s}}\dd y+\frac1{2\pi s}\int_0^\infty
 \frac{F(t+y)-F(x)}
 {\sqrt y\,(1+y/s)^{3/2}}\dd y.
\end{equation}
For the integral over the left ray, use
\[
 \frac1{\sqrt{1+y/s}}
 =1-\frac y2\int_0^{1/s}\frac{\dd r}{(1+ry)^{3/2}}.
\]
The interchange of the $y$- and $r$-integrals is justified
by the boundedness of $F$ and the identity
\begin{equation}\label{kernel-mass}
 \int_0^\infty\frac{\dd y}{\sqrt y\,(1+ry)^{3/2}}
 =\frac2{\sqrt r},
 \qquad r>0.
\end{equation}
Indeed, an antiderivative is $2\sqrt{y/(1+ry)}$.
The right-hand side of \eqref{kernel-mass} is integrable
at $r=0$.

Using \eqref{rayB}, \eqref{B-derivative} and
\eqref{kernel-mass}, we find that the contribution from
the left ray in \eqref{D-rays} is
\[
 -B_x(x,0)+\frac14\int_0^{1/s}B(x,r)\dd r
 +\frac{F(x)-e^{-1}}{\pi\sqrt s}.
\]
The contribution from the right ray is
\[
 -\frac1{2s}B(t,1/s)
 -\frac{F(x)-e^{-1}}{\pi\sqrt s}.
\]
Adding the two contributions proves \eqref{split}.
\end{proof}

\subsection{Proof of the comparison lemma}

\begin{proof}[Proof of Lemma~\ref{all}]
By \eqref{profiledef} and Lemma~\ref{fourier}, the function
$F$ is continuous, even and $2\pi$-periodic, with mean $1/e$.
The inequality $G\ge F$ follows from \eqref{profile-difference},
and Lemma~\ref{minimum} gives $G\ge5/8$. Thus
\eqref{lower-G} holds.

Lemma~\ref{interior-comparison} proves
\eqref{compare-interior}. Since $G\ge5/8$, the inequality
\eqref{compare-all} also holds whenever $u,v\ge\pi$.
It remains to establish
\begin{equation}\label{arbitrary-comparison}
 H_IF(q)\le G(q)
\end{equation}
for points near an endpoint of $I$.

We induct on the number of translates of $(-R,R)$ by multiples
of $2\pi$ that meet $I$. If there is exactly one, translate
its center to zero. Since $I$ misses the two neighboring
translates, $I\subset(R-2\pi,2\pi-R)$. If there is none,
translate $I$ into the gap $[R,2\pi-R]$. In either case
Lemma~\ref{single} proves \eqref{arbitrary-comparison}.

Suppose that $I$ meets at least two translates and that
\eqref{arbitrary-comparison} holds for every interval meeting
fewer translates. By periodicity, we may assume that the
centers of the first and last translates meeting $I$ are
$0$ and $2\pi j$, respectively, where $j\ge1$. We can
therefore write
\begin{equation}\label{interval-position}
 I=(-x,t),\qquad t=2\pi j+y,\qquad
 -R<x,y\le2\pi-R.
\end{equation}
Indeed, the left endpoint is strictly less than $R$ and at
least $R-2\pi$, since $I$ meets the central translate and
misses its left neighbor. The corresponding bounds at the
right endpoint give the stated range of $y$. In particular,
$t>2\pi-R$. Fix $q\in I$.

\medskip
\noindent\emph{Reduction of the endpoint positions.}
We first show that the ranges $0<x<\pi/2$ and
$-R<x<-\pi/2$ can be excluded by varying the left endpoint.

Setting $r=0$ in \eqref{rayFourier} gives
\[
 B(x,0)=\sum_{k\ge1}c_k\cos(kx+\pi/4).
\]
By \eqref{sums}, the differentiated series converges
absolutely and uniformly. Hence
\begin{equation}\label{B-first-derivative}
 \left|-B_x(x,0)-c_1\cos(x-\pi/4)\right|
 \le\sum_{k\ge2}k|c_k|<0.10.
\end{equation}

Suppose first that $0<x<\pi/2$. Then
$\cos(x-\pi/4)\ge1/\sqrt2$ and $s=x+t>2\pi-R$.
By \eqref{split}, \eqref{B-uniform},
\eqref{first-harmonic} and \eqref{B-first-derivative},
\begin{equation}\label{D-positive}
 \begin{aligned}
 D(x,t)
 &\ge\frac{0.32}{\sqrt2}-0.10
       -\frac{0.35}{4s}-\frac{0.35}{2s}\\
 &\ge\frac{0.32}{\sqrt2}-0.10
       -\frac{3(0.35)}{4(2\pi-R)}>0.
 \end{aligned}
\end{equation}
By \eqref{slide-left} and \eqref{D-positive}, increasing $x$
to $\pi/2$ increases $H_IF(q)$. The enlarged interval meets
the same number of translates of $(-R,R)$. Thus it suffices
to prove \eqref{arbitrary-comparison} with $x=\pi/2$.

Now suppose that $-R<x<-\pi/2$. For
$0\le\alpha\le\pi/4$, we have
\[
 -\pi<x+\alpha<-\pi/4,
 \qquad
 \cos(x+\alpha)\le\frac1{\sqrt2}.
\]
Applying \eqref{angular-form} to the first harmonic in
\eqref{rayFourier} and using \eqref{first-harmonic}, we obtain
\begin{equation}\label{B-left}
 B(x,r)\le\frac{0.321}{\sqrt2}+0.029<0.26
 \qquad(r\ge0).
\end{equation}
Since $\cos(x-\pi/4)<0$ and $s>x+2\pi-R$, equations
\eqref{split}, \eqref{B-uniform}, \eqref{B-first-derivative}
and \eqref{B-left} give
\begin{equation}\label{D-negative}
 \begin{aligned}
 D(x,t)
 &\le0.32\cos(x-\pi/4)+0.10
       +\frac{0.26}{4s}+\frac{0.35}{2s}\\
 &\le0.32\cos(x-\pi/4)+0.10
       +\frac{0.24}{x+2\pi-R}.
 \end{aligned}
\end{equation}
The last expression in \eqref{D-negative} is convex on
$[-R,-\pi/2]$, since its second derivative is
\[
 -0.32\cos(x-\pi/4)+\frac{0.48}{(x+2\pi-R)^3}>0.
\]
Its endpoint values are
\[
 -0.32\cos(1-\pi/4)+0.10+\frac{0.24}{\pi-2}<0
\]
and
\[
 -\frac{0.32}{\sqrt2}+0.10+\frac{0.24}{\pi-1}<0.
\]
Here we used $\cos(1-\pi/4)>0.976$ and $\pi>3.14$.
By continuity the upper bound in \eqref{D-negative} holds
also at the endpoints. Convexity bounds it by the larger of
the two negative endpoint values. Thus $D(x,t)<0$ throughout
$[-R,-\pi/2]$.

By \eqref{slide-left}, decreasing $x$ increases $H_IF(q)$
as long as $q$ remains in $I$. If $q\le R$, we decrease $x$
until the left endpoint approaches $q$. As $\xi\downarrow-q$,
the pair $(\xi,t)$ tends to $(-q,t)$ with $t-q>0$.
The locally uniform limit in \eqref{tip} and continuity of
$D$ give
\[
 H_IF(q)\le\lim_{\xi\downarrow -q}H_{(-\xi,t)}F(q)
 =F(q)\le G(q).
\]
If $q>R$, we may decrease $x$ to $-R$. The resulting interval
$(R,t)$ meets one fewer translate of $(-R,R)$, so the induction
hypothesis gives
\[
 H_IF(q)\le H_{(R,t)}F(q)\le G(q).
\]

Reflection about $\pi j$ interchanges $x$ and $y$ in
\eqref{interval-position}. Since $F$ and $G$ are even and
$2\pi$-periodic, both the Poisson integral and the desired
comparison are invariant under the reflection
$q\mapsto2\pi j-q$. We may consequently repeat the endpoint
reduction for $y$ and then arrange that $q$ is closer to the
left endpoint. We are left with
\begin{equation}\label{reduced-position}
 x,y\in[-\pi/2,0]\cup[\pi/2,2\pi-R],
 \qquad u\le v.
\end{equation}
By \eqref{middle}, it suffices to consider $u<\pi$.

\medskip
\noindent\emph{Case 1. $-\pi/2\le x\le0$.}
For $0\le\alpha\le\pi/4$, we have
$\cos(x+\alpha)\ge0$. Since $c_1>0$, equations
\eqref{rayFourier} and \eqref{angular-form} show that the
first harmonic of $B(x,r)$ is nonnegative. By
\eqref{ray-average}, its contribution to $H_IF(q)-e^{-1}$
from the left ray is therefore nonpositive.

If $y\le0$, the first harmonic on the right ray also gives a
nonpositive contribution, since $t=2\pi j+y$. Otherwise,
\eqref{reduced-position} implies that $y\ge\pi/2$, and hence
\[
 s=2\pi j+x+y\ge2\pi.
\]
Using $u\le v$, we see from \eqref{ray-average} and
\eqref{first-harmonic} that the contribution of the first
harmonic from the right ray is at most
\[
 c_1\sqrt{\frac{u}{sv}}
 \le\frac{0.321}{\sqrt{2\pi}}.
\]

For the remaining harmonics, the positivity and normalization
of the Poisson kernel in \eqref{poisson} give the uniform bound
\[
 \left|H_I\left(
 \sum_{k\ge2}\sqrt{\pi k}\,c_k\cos(k\,\cdot)
 \right)(q)\right|
 \le\sum_{k\ge2}\sqrt{\pi k}\,|c_k|<0.10
\]
by \eqref{sums}. We conclude that
\[
 H_IF(q)
 \le\frac1e+\frac{0.321}{\sqrt{2\pi}}+0.10
 <\frac58\le G(q).
\]

\medskip
\noindent\emph{Case 2. $\pi/2\le x\le2\pi-R$.}
Since $u<\pi$, we have
\[
 q=u-x<\frac{\pi}{2}<R.
\]
In particular, $q\in(-x,R)$. We shall compare $H_IF(q)$
with $H_{(-x,R)}F(q)$ by varying the right endpoint.

Figure~\ref{fig:slide} shows the two intervals in the comparison.
For $R\le b\le 2\pi-R$, Lemma~\ref{single} applies to $(-x,b)$.
Once $b$ passes $2\pi-R$, the interval meets a second translate
of $(-R,R)$. We then compare the coefficients of $\sqrt{q+x}$
in \eqref{tip} and recover the comparison at the fixed point
$q$ by integration by parts.

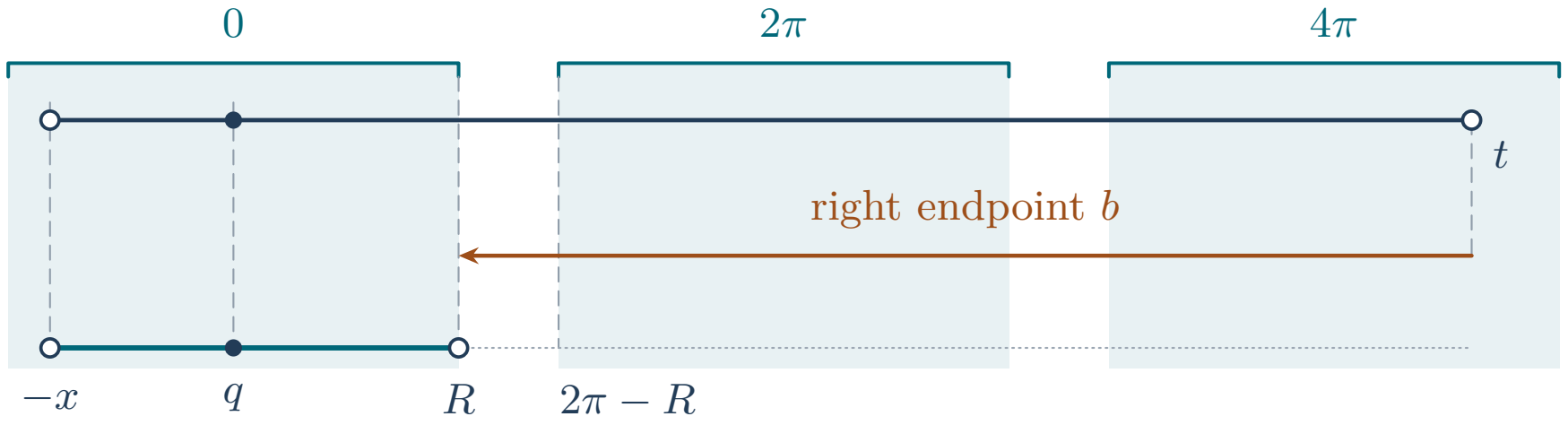
\begin{figure}[htbp]
\centering
\begin{tikzpicture}[proof diagram,x=2.03cm,y=1cm]
  \pgfmathsetmacro{\edgeR}{0.5+1/pi}
  \foreach \a/\b in {0/0,2/{2\pi},4/{4\pi}}{
    \fill[curveblue!9] (\a-\edgeR,-0.15) rectangle (\a+\edgeR,2.10);
    \draw[curveblue,line width=0.75pt]
      (\a-\edgeR,2.00)--(\a-\edgeR,2.10)--(\a+\edgeR,2.10)
      --(\a+\edgeR,2.00);
    \node[above=2pt,curveblue] at (\a,2.10) {$\b$};
  }
  \draw[curveink!50,densely dashed] (-0.66667,1.81)--(-0.66667,0);
  \draw[curveink!50,densely dashed] (0,1.81)--(0,0);
  \draw[curveink!50,densely dashed] (\edgeR,2.00)--(\edgeR,0);
  \draw[curveink!50,densely dashed] (2-\edgeR,2.00)--(2-\edgeR,0);
  \draw[curveink!50,densely dashed] (4.5,1.68)--(4.5,0.68);
  \draw[line width=0.9pt] (-0.66667,1.68)--(4.5,1.68);
  \draw[curveblue,line width=1.1pt] (-0.66667,0)--(\edgeR,0);
  \draw[curveink!45,densely dotted] (\edgeR,0)--(4.5,0);
  \foreach \a/\b in {-0.66667/1.68,4.5/1.68,-0.66667/0,\edgeR/0}
    \draw[fill=white,line width=0.7pt] (\a,\b) circle(1.9pt);
  \foreach \b in {1.68,0}
    \fill (0,\b) circle(1.8pt);
  \node[below=4pt] at (-0.66667,0) {$-x$};
  \node[below=4pt] at (0,0) {$q$};
  \node[below=4pt] at (\edgeR,0) {$R$};
  \node[anchor=north west,yshift=-4pt,inner xsep=0pt] at (2-\edgeR,0)
    {$2\pi-R$};
  \node[below right=1pt] at (4.5,1.68) {$t$};
  \draw[curveochre,->,line width=0.85pt]
    (4.5,0.68)--node[midway,above=2pt] {right endpoint $b$}
    (\edgeR,0.68);
\end{tikzpicture}
\caption{The endpoint comparison in Case~2, with
$x=2\pi/3$, $q=0$, and $t=9\pi/2$. The shaded strips are
translates of $(-R,R)$. The upper segment represents $(-x,t)$
and the lower segment represents $(-x,R)$.}
\label{fig:slide}
\end{figure}

We first prove that
\begin{equation}\label{D-comparison}
 D(x,b)\le D(x,R)\qquad(b\ge R).
\end{equation}
For $R\le b\le2\pi-R$, the endpoint comparison
\eqref{endpoint-comparison} holds at every point $\xi\in(-x,R)$.
Thus
\[
 \frac{H_{(-x,b)}F(\xi)-F(\xi)}{\sqrt{\xi+x}}
 \le
 \frac{H_{(-x,R)}F(\xi)-F(\xi)}{\sqrt{\xi+x}}.
\]
Letting $\xi\downarrow-x$ gives \eqref{D-comparison} by
\eqref{tip}. The point $q$ in \eqref{arbitrary-comparison}
remains fixed.

Suppose now that $b\ge2\pi-R$. Subtracting \eqref{split}
at the right endpoints $b$ and $R$ eliminates $B_x(x,0)$
and gives
\begin{equation}\label{D-difference}
 2(x+R)\bigl(D(x,b)-D(x,R)\bigr)
 =-\frac{x+R}{2}
 \int_{1/(x+b)}^{1/(x+R)}B(x,r)\dd r
 +B\left(R,\frac1{x+R}\right)
 -\frac{x+R}{x+b}B\left(b,\frac1{x+b}\right).
\end{equation}
Since $x+R\ge\pi+1>4$, the estimate \eqref{corner} applies
at $r=1/(x+R)$. Using \eqref{B-uniform} to bound the integral
in \eqref{D-difference}, we obtain
\begin{equation}\label{D-difference-bound}
 \begin{aligned}
 2(x+R)\bigl(D(x,b)-D(x,R)\bigr)
 &\le0.175\left(1-\frac{x+R}{x+b}\right)-0.28-\frac{x+R}{x+b}B\left(b,\frac1{x+b}\right)\\
 &=-0.105-\frac{x+R}{x+b}
 \left(0.175+B\left(b,\frac1{x+b}\right)\right).
 \end{aligned}
\end{equation}

For fixed $b\ge R$, the derivative of $(x+R)/(x+b)$ with
respect to $x$ is $(b-R)/(x+b)^2\ge0$. Since $x\le2\pi-R$,
\begin{equation}\label{endpoint-ratio}
 \frac{x+R}{x+b}\le\frac{2\pi}{2\pi+b-R}.
\end{equation}

If $2\pi-R\le b\le5\pi/2$, then
$b\notin(\pi/2,\pi)$ modulo $2\pi$. By \eqref{quadrant}
and \eqref{endpoint-ratio},
\[
 B\left(b,\frac1{x+b}\right)>-0.29,
 \qquad
 \frac{x+R}{x+b}
 \le\frac{2\pi}{3\pi-2}<0.85.
\]
It follows from \eqref{D-difference-bound} that
\[
 2(x+R)\bigl(D(x,b)-D(x,R)\bigr)
 <-0.105+0.85(0.29-0.175)<0.
\]

If $b>5\pi/2$, then \eqref{B-uniform} and
\eqref{endpoint-ratio} give
\[
 B\left(b,\frac1{x+b}\right)>-0.35,
 \qquad
 \frac{x+R}{x+b}
 <\frac{2\pi}{4\pi-1}<0.55.
\]
Substituting into \eqref{D-difference-bound}, we obtain
\[
 2(x+R)\bigl(D(x,b)-D(x,R)\bigr)
 <-0.105+0.55(0.35-0.175)<0.
\]
This proves \eqref{D-comparison} for all $b\ge R$.

To pass from \eqref{D-comparison} to the comparison at $q$,
we use the sign of $D(x,b)-D(x,R)$ for every $b\in[R,t]$.
No sign condition on $\partial_bD(x,b)$ is needed. By
\eqref{slide-right} and \eqref{slide-D},
\[
 \frac{\partial}{\partial b}H_{(-x,b)}F(q)
 =2\sqrt u\sqrt{\frac{x+b}{b-q}}\,
       \frac{\partial}{\partial b}D(x,b).
\]
Integrating with respect to $b$ from $R$ to $t$ gives
\begin{equation}\label{endpoint-integral}
 \frac{H_IF(q)-H_{(-x,R)}F(q)}{2\sqrt u}
 =\int_R^t\sqrt{\frac{x+b}{b-q}}\,
       \frac{\partial}{\partial b}D(x,b)\dd b.
\end{equation}
Since
\[
 \frac{d}{db}\sqrt{\frac{x+b}{b-q}}
 =-\frac{u}{2\sqrt{x+b}\,(b-q)^{3/2}},
\]
integration by parts in \eqref{endpoint-integral}, with
$D(x,b)-D(x,R)$ as the primitive, yields
\begin{align*}
 \frac{H_IF(q)-H_{(-x,R)}F(q)}{2\sqrt u}
 ={}&\sqrt{\frac{x+t}{t-q}}\,
       \bigl(D(x,t)-D(x,R)\bigr)+\frac u2\int_R^t
 \frac{D(x,b)-D(x,R)}
 {\sqrt{x+b}\,(b-q)^{3/2}}\dd b.
\end{align*}
Both terms on the right-hand side are nonpositive by
\eqref{D-comparison}. Therefore,
\[
 H_IF(q)\le H_{(-x,R)}F(q)\le G(q),
\]
where the second inequality follows from
\eqref{single-comparison}.

The induction proves \eqref{arbitrary-comparison} for every
bounded open interval $I$. Together with \eqref{middle} and
Lemma~\ref{minimum}, we obtain all the assertions of
Lemma~\ref{all}.
\end{proof}

\end{document}